\documentclass[11pt]{amsart}
\usepackage[margin=1.15in]{geometry}
\usepackage{lmodern}
\usepackage[T1]{fontenc}
\usepackage{amsmath,amssymb,amsthm,mathtools}
\usepackage{enumitem}
\usepackage[hidelinks]{hyperref}
\usepackage[capitalise,nameinlink]{cleveref}

\numberwithin{equation}{section}
\theoremstyle{plain}
\newtheorem{theorem}{Theorem}[section]
\newtheorem{lemma}[theorem]{Lemma}
\newtheorem{proposition}[theorem]{Proposition}
\newtheorem{corollary}[theorem]{Corollary}
\newtheorem{mainthm}{Theorem}

\theoremstyle{definition}

\newtheorem{example}[theorem]{Example}
\newtheorem{remark}[theorem]{Remark}
\crefname{mainthm}{Theorem}{Theorems}
\crefname{theorem}{Theorem}{Theorems}
\crefname{lemma}{Lemma}{Lemmas}
\crefname{proposition}{Proposition}{Propositions}
\crefname{corollary}{Corollary}{Corollaries}
\crefname{remark}{Remark}{Remarks}
\crefname{example}{Example}{Examples}
\crefname{definition}{Definition}{Definitions}

\newcommand{\Spec}{\operatorname{Spec}}
\newcommand{\Proj}{\operatorname{Proj}}
\newcommand{\Ad}{\operatorname{Ad}}

\newcommand{\Aff}{\mathrm{Aff}}
\newcommand{\PP}{\mathbb{P}}
\newcommand{\A}{\mathbb{A}}
\newcommand{\Z}{\mathbb{Z}}
\newcommand{\Q}{\mathbb{Q}}
\newcommand{\C}{\mathbb{C}}
\newcommand{\F}{\mathbb{F}}
\newcommand{\cP}{\mathcal{P}}
\newcommand{\cQ}{\mathcal{Q}}
\newcommand{\cG}{\mathcal{G}}
\newcommand{\cO}{\mathcal{O}}
\newcommand{\cS}{\mathcal{S}}
\newcommand{\Pe}{P_{\mathbf e}}
\newcommand{\e}{\mathbf{e}}
\newcommand{\m}{\mathfrak{m}}
\newcommand{\p}{\mathfrak{p}}
\newcommand{\mm}{\mathbf{m}}
\newcommand{\cH}{\mathcal{H}}
\newcommand{\cV}{\mathcal{V}}
\newcommand{\cX}{\mathcal{X}}
\newcommand{\cR}{\mathcal{R}}
\newcommand{\length}{\operatorname{length}}
\DeclareMathOperator{\Res}{Res}

\title[Fixed-residue differentials in the first band]{Fixed-residue differentials and collision diagonals in positive characteristic}

\author{Soumyadip Das}
\address{Mathematics,
Indian Institute of Technology Jammu, Jagti, NH-44, Nagrota, Jammu - 181221, J\&K, India}
\email{soumyadip.das@iitjammu.ac.in}


\date{\today}

\begin{document}

\begin{abstract}
Let $k$ be an algebraically closed field of characteristic $p>0$. For $N\ge3$, given pole orders $m_1, \dots, m_N$ with $M= \sum_i \, m_i \leq p$ and nonzero residues $e_1, \dots, e_N \in k$ with $\sum_i \, e_i=0$, we count the differentials on $\PP^1_k$ with labeled poles of these orders and residues at distinct points and one zero, up to affine changes of coordinates. We show that they form a finite reduced scheme with exactly
\[
\sum_{\cP} \, (-1)^{|\cP|-1} \, (M-1)^{|\cP|-2} \prod_{B \in \cP} \, \frac{(M_B-1)!}{(M_B-|B|)!}
\]
points, where the sum runs over the partitions of $\{1, \dots, N\}$ into blocks of residue sum zero, and $M_B$ is the total order of the poles in $B$. For simple poles, these configurations are the strict points of Henrio's moment scheme, which governs the vertices of Hurwitz trees. Over $\C$, the formula is due to Sugiyama for simple poles and to Chen and Prado in general, but in characteristic $p$ the vanishing pattern of the subset sums of the residues need not occur in characteristic zero, and then the count cannot be obtained by reduction modulo $p$. We prove the formula directly in characteristic $p$ by degenerating the residues along a general line. A second proof cuts the scheme defined by the equations one equation at a time and computes the multiplicities of its collision diagonals. We also show that the count is the degree of a finite \'{e}tale family over each stratum of residues with a fixed resonance pattern.
\end{abstract}

\maketitle

\section{Introduction}\label{sec:intro}
Let $k$ be an algebraically closed field of characteristic $p>0$. We consider the following enumerative question. Given positive integers $m_1, \dots, m_N$ and nonzero elements $e_1, \dots, e_N$ of $k$ with $e_1+ \dots+ e_N=0$, how many meromorphic differentials on
$\PP^1_k$, up to change of coordinate, have poles of order $m_i$ and residue $e_i$ at distinct points $T_1,\dots,T_N$ of $\A^1(k)$, and all their zeros at a single point?

Put $M = \sum_i \, m_i$. Such a differential has $M-2$ zeros counted with multiplicity. Moved the zero to $\infty$, it has the form
\[
\eta_{T,c}=\frac{c\,dZ}{\prod_{i=1}^N(Z-T_i)^{m_i}},\hspace{5pt} c \in k^\times.
\]
The remaining coordinate changes form the affine group $\Aff = \{Z\mapsto aZ+b : a \neq 0\}$, acting by $(T,c) \mapsto (aT+b, a^{M-1}c)$. We count its orbits, with the poles labeled. For $M=2$, there are two simple poles and no zero; we retain this case only as the normalized two-pole base case in the counting recursion. The case of simple poles is the one that matters most for covers. Then the differential is
\[
\omega_{\e,T}=\sum_{i=1}^N\frac{e_i\,dZ}{Z-T_i},
\]
and the condition is that it vanishes to order $h-1$ at $\infty$, where $h=N-1$.

The question arises in the study of Galois covers in characteristic $p$. When the poles are simple and the residues lie in $\F_p$, the differential is logarithmic, of the form $df/f$. A logarithmic differential with a unique zero of order $h-1$ is a \emph{good deformation datum} of conductor $h$; see \cite{BWZ}. Green and Matignon related such differentials to automorphisms of the open $p$-adic disc; see \cite{GreenMatignon2}. For the automorphisms they
consider, with $m+1$ fixed points ($0<m<p$) and no inertia at the uniformiser, the reduced fixed-point positions $t_0, \dots, t_m$ satisfy $\sum_{i=0}^m \, h_i t_i^\nu=0$ for $0 \leq \nu \leq m-1$, where the integers $h_i$ are prime to $p$. They proved finiteness of strict solutions after fixing two points (cf. \cite[Prop.~III.3.3]{GreenMatignon2}), and existence in \cite[Prop.~III.4.5.1]{GreenMatignon2} when no nonempty proper subset of the $h_i$ has sum divisible by $p$. With $h=m$ and $e_i$ the class of $h_i$ in $k$,
these are exactly our simple-pole moment equations. We determine their number for every residue vector in this range.

For automorphisms with more complicated reduction, the differentials occur on the components of a tree of projective lines, as encoded in Henrio's Hurwitz trees (cf. \cite{Henrio}; also see \cite{GreenMatignon2,BrewisWewers,ObusSurvey}). When the differential at a vertex has a single zero, realizing the vertex amounts to finding a point on an affine scheme defined by power sums \cite[\S3.5, proof of Prop.~3.18]{Henrio}. Related logarithmic differentials also appear in the spaces $L_{m+1,n}$ studied by Pagot (cf. \cite{Pagot}) and by Matignon, Pagot and Turchetti (cf. \cite{MPT}) in connection with lifting actions of $(\Z/p\Z)^n$. Further applications to covers with prescribed ramification are discussed in \cite{HOPS}. In fact, we encountered our problem in \cite{Das}; there, finite covers of the affine line are constructed once a certain system of equations admits a solution (cf. \cite[Assumption~3.8]{Das}), and it follows that this is equivalent to the existence of good deformation data.

Henrio's scheme is defined as follows. Expanding at $\infty$ in $w=1/Z$ gives
\[
\omega_{\e,T} = -\sum_{\nu \geq 0} \, F_\nu(T) \,w^{\nu-1}\,dw, \hspace{5pt}\text{\rm where } F_\nu(T)=\sum_{i=1}^N \, e_i T_i^\nu ,
\]
and $F_0 = \sum_i \, e_i=0$. Since $F_0=0$, the differential
$\omega_{\e,T}$ vanishes to order at least $h-1$ at $\infty$ precisely when the \emph{moments} $F_1,\dots,F_{h-1}$ vanish at $T$. For distinct poles, these conditions give the required order exactly, since a nonzero differential with $N=h+1$ simple poles has total zero order $N-2=h-1$. The \emph{moment scheme} is the subscheme of $\A^N_k$ cut out by $F_1, \dots, F_{h-1}$, and its \emph{strict part} is the open subscheme where the $T_i$ are distinct. We write $n_h(\e)$ for the number of $\Aff$-orbits of strict points. Henrio proved that the strict part is regular, that $\Aff$ acts freely on it, and that it is nonempty under a combinatorial condition; see \cite[Prop.~3.16, Rem.~3.17]{Henrio}. Bouw, Wewers and Zapponi found a necessary condition and a different sufficient condition in terms of integer lifts of the residues \cite[Cor.~4.2, Thm.~4.5]{BWZ}.

We determine the number of solutions exactly when $M \leq p$, a range we call the \emph{first band}. For simple poles, it is the range $h < p$ of Green and Matignon's finiteness theorem. Call a subset $B \subseteq \{1,\dots,N\}$ \emph{adapted} if $\sum_{i\in B} \, e_i=0$ in $k$, and a set partition $\cP$ of $\{1, \dots, N\}$ adapted if all its blocks are. Put $M_B = \sum_{i\in B} \, m_i$, and let $n_\mm(\e)$ be the number of $\Aff$-orbits of pairs $(T,c)$, with distinct $T_i$, such that $\eta_{T,c}$ has residue $e_i$ at $T_i$ for every $i$. Only the vanishing of the subset sums is tested in $k$; all the other numbers below are integers.

\begin{mainthm}\label[mainthm]{thm:A}
Let $\mm \in \Z^N_{\geq 1}$ with $M = \sum_i \, m_i \leq p$, and let $\e \in(k^\times)^N$ have sum zero. The configurations counted by $n_\mm(\e)$ form, modulo $\Aff$, a finite reduced $k$-scheme, and
\begin{equation}\label{eq:mainM}
n_\mm(\e) = \sum_{\cP\text{ \rm adapted}} \, (-1)^{|\cP|-1}(M-1)^{|\cP|-2} \prod_{B\in\cP} \, \frac{(M_B-1)!}{(M_B-|B|)!}.
\end{equation}
If $M \geq 3$, a differential on $\PP^1_k$ with the prescribed poles, residues and one zero exists if and only if the right-hand side is positive. For $M=2$, the count is $1$, but the differential has no zero.
\end{mainthm}

For simple poles, $M=N=h+1$, and $M \leq p$ means $h<p$, and $(M_B-1)!/(M_B-|B|)! = (|B|-1)!$. Set
\[
\mu(\cP) = \prod_{B\in\cP} \, (|B|-1)!, \hspace{5pt} \text{\rm and } \Pe(t) = \sum_{\cP\text{ \rm adapted}} \, \mu(\cP) \, t^{|\cP|} \in \Z[t].
\]

\begin{corollary}\label[corollary]{cor:simple}
Let $1 \leq h<p$ and let $\e \in (k^\times)^{h+1}$ have sum zero. The strict moment scheme modulo $\Aff$ is a finite reduced $k$-scheme, and
\begin{equation}\label{eq:main}
n_h(\e) = -\frac{\Pe(-h)}{h^2} = \sum_{\cP\text{ \rm adapted}} \,(-1)^{|\cP|-1} h^{|\cP|-2} \mu(\cP).
\end{equation}
When $h \geq 2$ and $\e \in(\F_p^\times)^{h+1}$, there is an $f \in k(Z)$ such that $df/f$ has simple poles with residues $e_1, \dots, e_{h+1}$ and exactly one zero if and only if the right-hand side is positive.
\end{corollary}

The one-block partition contributes $(M-2)!/(M-N)!$, the nonresonant count. The other adapted partitions give the corrections. For six simple poles with residues arranged in three opposite pairs, the count is generically $11$, and falls to $7$ when an additional
triple-sum resonance occurs; see \Cref{ex:pairs}. Higher-order poles give different weights. For example, when $p=5$, $\mm=(2,1,1,1)$ and $\e=(1,-1,1,-1)$, the two adapted partitions into pairs each contribute $2$, giving $n_\mm(\e)=6-4=2$; see \Cref{ex:mixed}.

Over $\C$, the formula is known, and it was first found in a different language. A polynomial $f$ of degree $N$ with distinct fixed points gives the differential $dZ/(Z-f(Z))$, which has simple poles at the fixed points, residue $(1-\lambda_i)^{-1}$ at a fixed point of multiplier $\lambda_i$, and no zero in $\A^1$. After the pole labels and affine normalization are fixed, this identifies the simple-pole count with the corresponding labeled fixed-point multiplier problem for polynomials. One must distinguish this labeled fiber from formulations in which multipliers are regarded as an unordered collection. Sugiyama solved this problem over $\C$ by a recursion (cf. \cite{Sugiyama1}) and later found the closed formula in \cite[Thm.~I]{Sugiyama2}, which is our \eqref{eq:main}. From the point of view of differentials, Gendron and Tahar treated generic residues in \cite{GendronTahar}, and Chen and Prado obtained a formula for arbitrary residues and poles of arbitrary order in \cite[Thm.~1.2]{ChenPrado}, by intersection theory on a compactified moduli space of differentials; their formula is \eqref{eq:mainM} (cf. \Cref{rem:chen-prado}).

The main new difficulty lies in characteristic $p$. Although the complex counting formula can sometimes be transported (cf. \Cref{prop:horizontal}) to characteristic $p$ by reduction, not every resonance pattern in characteristic $p$ can occur in
characteristic zero. For example, when $p=7$, the residue vector $(1,1,2,3,3,5,6)$ has seven adapted subsets whose incidence vectors
are linearly independent over $\Q$. Any complex residue vector satisfying these seven zero-sum conditions would therefore have all its entries zero. Nevertheless, \Cref{thm:A} gives $n_6=12$
for this vector; see \Cref{ex:vertical}. We therefore work directly in characteristic $p$. For nonresonant residues the count is a B\'ezout number, as Sugiyama observed for simple poles \cite{Sugiyama1}. To count an arbitrary fiber, we vary the residues along a general line and record the configurations that degenerate through collisions of poles. This leads to a recursion
whose solution is \eqref{eq:mainM}.

The projective scheme defined by the moment-type equations contains more geometry than its strict finite locus. After setting $T_1=0$, quotienting the remaining nonzero coordinate vectors by scaling gives the ambient space $\PP^{N-2}$. By \Cref{prop:moment-form}, the strict configurations with residues $\e$ form the locus of points with distinct coordinates in the scheme $X_\e \subseteq \PP^{N-2}$, defined by $N-2$ explicit forms $\Xi_1, \dots, \Xi_{N-2}$ of degrees
$M-N+1, \dots, M-2$. For simple poles, $\Xi_q=F_q/q$.

Every adapted partition with $b \geq 2$ blocks determines a collision diagonal in $X_\e$, a linear subspace of dimension $b-2$.
Thus adapted partitions with three or more blocks give positive-dimensional boundary loci. These loci can intersect, so a direct B\'ezout count cannot distinguish strict solutions from collision contributions.

To account for the collision components, we use a residual cutting procedure in the spirit of St\"uckrad--Vogel; see \cite{FOV}. We impose the equations successively and remove the components supported on the boundary by saturation. Put $C_0=(0)$ and
\begin{equation}\label{eq:flag}
D_j = C_{j-1}+(\Xi_j), \hspace{5pt} \text{\rm where } C_j = D_j:\Xi_{j+1}^\infty, \ \  1\leq j\leq N-2
\end{equation}
in $\cR=k[T_2, \dots, T_N]$. Here $\Xi_{N-1}$ is one further form,
of degree $M-1$, whose value on a strict configuration is $c/(M-1)$. We show that each equation properly cuts the retained scheme, while saturation removes the components on which the next equation vanishes identically. At the final step, $\Proj(\cR/C_{N-2})$ is the strict configuration scheme. Let $\beta_j$ denote the degree discarded at the $j$-th step. Let $\beta_j$ be the degree discarded at step $j$. For a block $B$, write $\mm_B = (m_i)_{i\in B}$ and
$\e_B = (e_i)_{i\in B}$. When $B$ is adapted, $n_{\mm_B}(\e_B)$
denotes its configuration count; in particular, $n_{\mm_B}(\e_B)=1$ when $|B|=2$.

\begin{mainthm}\label[mainthm]{thm:B}
Let $\mm$ and $\e$ be as in \Cref{thm:A}. At the $r$-th step of the degree flag, $1 \leq r\leq N-2$, the discarded components are collision diagonals corresponding to adapted partitions $\cP$ with $|\cP|=N-r$.

The multiplicity contributed by such a diagonal is
\[
\prod_{B\in\cP}(M_B-1)\,n_{\mm_B}(\e_B).
\]

A diagonal contribution occurs only when this product is nonzero and no other components are discarded. Consequently,
\[
\beta_r = \sum_{\substack{\cP\text{ \rm adapted}\\|\cP|=N-r}} \, 
\prod_{B\in\cP} \, (M_B-1) \, n_{\mm_B}(\e_B).
\]
The number of strict configurations is therefore
\[
n_\mm(\e) = \frac{(M-2)!}{(M-N)!} - \sum_{r=1}^{N-2} \, \frac{(M-2)!}{(M-N+r)!}\,\beta_r.
\]
\end{mainthm}

For simple poles $M=N=h+1$ and $M_B-1=|B|-1$, and $\Xi_q$ generates the same ideal as the moment $F_q$. So we obtain:

\begin{corollary}\label[corollary]{cor:B-simple}
Let $1\le h<p$ and $1\le r\le h-1$. For the flag of moments, the components discarded at step $r$ are the collision diagonals of the adapted partitions $\cP$ with $h+1-r$ blocks and $\prod_{B\in\cP}(|B|-1)\,n(\e_B)\ne0$, and
\[
\beta_r=\sum_{\substack{\cP\text{ adapted}\\|\cP|=h+1-r}}\ \prod_{B\in\cP}(|B|-1)\,n(\e_B),\qquad
n_h(\e)=(h-1)!-\sum_{r=1}^{h-1}\frac{(h-1)!}{r!}\,\beta_r .
\]
\end{corollary}

Over $\C$, this corollary is Sugiyama's recursion: the multiplicity of a diagonal is \cite[Thm.~B]{Sugiyama1} and the formula for $n_h(\e)$ is \cite[Prop.~C]{Sugiyama1}. His proof also proceeds by cutting one equation at a time and separating the blocks with a confluent Vandermonde matrix, but its computation of the multiplicities is analytic: it rests on estimates over compact sets and on the degrees of proper holomorphic maps, which have no counterpart over $k$. We follow the same broad plan and replace both ingredients by arguments with residues. The formula for $n_\mm(\e)$ in \Cref{thm:B} is the recursion of the first proof term by term, so it gives a second proof of \Cref{thm:A}. A product in $\beta_r$ can be zero, and then the diagonal is not seen by the flag at all; see \Cref{ex:four}.

The residue map also makes the dependence on the resonance pattern precise. Over $\C$, Sugiyama proved that the fibers of the multiplier map form unbranched coverings over the strata where the pattern and the coincidences among the multipliers are fixed; see \cite[Main Thm.~II]{Sugiyama1}, and Chen, Mullane, Salter and Tahar have shown that the residual map on any stratum of meromorphic differentials is a locally trivial topological fibration over the strata of the resonance arrangement; see \cite[Thm.~1.3]{CMST}. In our setting, there is an algebraic version over a general base. The number $n_\mm(\e)$ is defined in the same way over every algebraically closed field.

\begin{mainthm}\label[mainthm]{thm:C}
Let $\mm \in \Z^N_{\ge1}$ with $M = \sum_i \, m_i$, let $\cS$ be a connected Noetherian scheme on which $(M-1)!$ is invertible, and let $\e \in (\cO(\cS)^\times)^N$ have sum zero and be such that every subset sum $\sum_{i\in A} \, e_i$ either vanishes identically or is a unit on $\cS$. Then the scheme of configurations $(T,c)$ over $\cS$ with distinct poles, $T_1=0$, $T_2=1$ and residues $\e$ is finite \'{e}tale over $\cS$, of constant degree $n_\mm(\e_{\bar\sigma})$ for every geometric point $\bar\sigma$ of $\cS$.
\end{mainthm}

For residue patterns admitting an integral lift with the same vanishing subset sums, \Cref{thm:C} applied over $\Z_{(p)}$ identifies the characteristic-$p$ count with the characteristic-zero
count. The criterion for such a lift is given in \Cref{prop:horizontal}.

\Cref{sec:method} outlines the proofs and \Cref{sec:prelim} gathers the commutative algebra we need. \Cref{sec:higher} contains the facts about residues, the equations and the count without resonances, and \Cref{sec:line} proves \Cref{thm:A} by degenerating the residues. The second proof, based on collision diagonals, residual intersections and local multiplicities, occupies \Cref{sec:moment,sec:block,sec:flag,sec:local,sec:proofs}. After some examples in \Cref{sec:examples}, \Cref{sec:strata} proves \Cref{thm:C} and makes the comparison with characteristic zero, and \Cref{sec:remarks} adds remarks on Hurwitz trees, integer lifts, and the range beyond the first band.

\section*{Acknowledgment}
The author is supported by the ANRF grant ANRF/ECRG/2024/000445/PMS.

\section{Notation, Examples, and Outline of the Proofs}\label{sec:method}

We collect the notation used in proofs and work through small examples before turning to the general arguments. Throughout, $k$ is algebraically closed of characteristic $p>0$, the pole orders
$\mm = (m_1,\ldots,m_N)$ are positive with $M=\sum_{i=1}^N \, m_i\le p,$, and $\e=(e_1,\ldots,e_N)\in(k^\times)^N$ with $\sum_{i=1}^N \, e_i=0$. The poles are labeled.  A \emph{strict configuration} consists of pairwise distinct $T_i$ and an amplitude $c \neq 0$ for which
\[
\eta_{T,c}=\frac{c\,dZ}{\prod_i(Z-T_i)^{m_i}}
\]
has residue $e_i$ at $T_i$. Affine changes of coordinates identify
configurations; when $N \geq 2$, we use the slice $T_1=0$, $T_2=1$.
The number of classes is denoted $n_\mm(\e)$.  For a nonempty set of
labels $A$, we use the restricted vectors $\mm_A$ and $\e_A$ and set
$n_{\mm_A}(\e_A)=0$ when $\sum_{i\in A} \, e_i \neq 0$. For a two-label set with vanishing residue sum, the count is $1$ (cf. \Cref{lem:two-poles}); the case $M_A=2$ has no zero and is understood
as this counting convention.

For each nonempty $A\subseteq[N]$, set $e_A=\sum_{i\in A}e_i$, $w_A=M_A-1$, and $\delta_A=M_A-|A|$. We call $w_A$ the  \emph{collision weight} (\emph{resonance degree} of Gendron–Tahar) and $\delta_A$ the \emph{excess pole order}. A subset is \emph{adapted} if $e_A=0$; a partition $\cP$ of $[N]$ is adapted if every block is adapted. Because each $e_i$ is nonzero, no adapted partition has a singleton block. A \emph{block} refers to a part of a set partition, whereas a \emph{cluster} refers to labels whose pole positions have the same reduction over a valuation ring.  We write $\Delta_\cP$ for the projective collision diagonal associated with $\cP$. The falling factorial is the polynomial
$(x)_r=x(x-1)\cdots(x-r+1)$, with $(x)_0=1$; it is meaningful
even when $x$ is a negative integer.  For an adapted block set $\Psi(A) = w_A \, n_{\mm_A}(\e_A)$ and $\Upsilon(A)=(M_A-1)_{|A|-1}$. In particular, $\Upsilon(A)$ depends only on the pole orders. The count $\Psi(A)$ includes the $w_A$ choices of internal scale when the amplitude is fixed.

\begin{example}\label[example]{ex:method-partitions}
Take four simple poles in characteristic $p=5$ with $\e =(1,-1,2,-2)$. The proper adapted subsets are exactly $\{1,2\}$ and $\{3,4\}$, so the only adapted partitions are $[4]$ and $\{\{1,2\},\{3,4\}\}$.  Here $M=4$, $\Upsilon([4])=(3)_3=6$, and each two-element block has $\Upsilon=1$ and collision weight $w=1$. Thus the partition formula of \Cref{thm:A} reads $n_3(\e)=\frac{6}{M-1}-1=2-1=1$. The one-block term is the nonresonant count $2$; the bipartition accounts for the one configuration lost at the collision boundary.
\end{example}

For higher-order poles, the moment equations are obtained by correcting the logarithmic differential $\sum_i \, e_i\,dZ/(Z-T_i)$ by an exact differential. The polynomial $\tilde Q_T = \prod_i \, (Z-T_i)^{m_i-1}$ records the excess pole orders, while $\Lambda_T$ is a truncated formal primitive at infinity of the negative logarithmic differential. The polynomial $R_T$ is chosen so that $f_T=R_T/\tilde Q_T$ matches the initial Laurent coefficients of $\Lambda_T$ at infinity. The remaining coefficients give the generalized moment equations $\Xi_q$, which measure the obstruction to obtaining the
required zero at infinity. We make this construction
precise in \Cref{sec:higher}.

\noindent\emph{The residue map and the first proof.}
On the affine slice $T_1=0$, $T_2=1$, the strict pairs $(T,c)$ form an open subscheme $\cH$ of affine space of dimension $N-1$. Taking residues defines a morphism to the hyperplane $\sum_i \, e_i=0$, also of dimension $N-1$. It is \'{e}tale in the first band (cf. \Cref{prop:etale}). When no proper subset is adapted, the generalized moment forms $\Xi_1, \ldots, \Xi_{N-2}$ have no common zero on the collision boundary. Their degrees are $\delta+1, \ldots, \delta+N-2$, where $\delta = M-N$. By B\'{e}zout's theorem, the nonresonant number is $(M-2)_{N-2} = \frac{(M-2)!}{(M-N)!}$. For resonant $\e$, choose $g$ with $\sum_i \, g_i=0$ and $g_A \neq 0$ for every nonempty proper $A$, and replace $\e$ by $\e(t) =\e+ tg$. The generic fiber is nonresonant. A solution specializing at $t=0$ either remains strict or has poles merging in an adapted partition. The cluster-residue estimate (cf. \Cref{lem:cluster}) controls the amplitude, while the local normal form (cf. \Cref{lem:normal-form}) rules out nested collisions for a general direction. For each nontrivial block $B$, its internal scale $s_B$ satisfies $w_Bv(s_B) = v(t)$. The rates may differ between blocks: it is the absence of further nested clusters, not equality of rates, that matters. After a tame base change, a colliding branch is described by a configuration of the collapsed poles and an internal configuration in each block (cf. \Cref{prop:branches}). Counting these branches gives the recursion of \Cref{cor:recursion}; the coarsening identity (cf. \Cref{lem:coarsening}) solves it.

\begin{example}\label[example]{ex:method-mixed}
Let $p=5$, $\mm=(2,1,1,1)$ and $\e=(1,-1,1,-1)$. Now $M=5$, $\delta=1$, and the two generalized moment equations have degrees $2$ and $3$. The nonresonant B\'{e}zout count is $2 \times 3 = 6$. There are precisely two proper adapted bipartitions, $\{\{1,2\}, \{3,4\}\}$, $\{\{1,4\},\{2,3\}\}$. For either partition, the block containing label $1$ has total pole order $3$ and collision weight $2$, while the other block has total pole order $2$ and weight $1$. Both internal two-pole counts equal $1$, so each partition contributes $2$ colliding branches. Hence, $n_\mm(\e)=6-2-2=2$. For a general residue deformation with $v(t)=1$, the two internal scales have valuations $1/2$ and $1$, respectively. This makes explicit why the blocks do not ``collide at the same rate''. The two strict configurations are written out in \Cref{ex:mixed}.
\end{example}

\noindent\emph{The projective equations and the second proof.}
Normalize only $T_1=0$ and work in $\PP^{N-2}$ with homogeneous coordinates $T_2,\ldots,T_N$. The forms $\Xi_q$ define the projective scheme $X_\e$; for simple poles $\Xi_q=F_q/q$, where $F_q = \sum_i \, e_i T_i^q$. Every adapted partition $\cP$ determines a linear diagonal $\Delta_\cP$ on which the coordinates within each block agree. If $\cP$ has $b$ blocks, this diagonal has dimension $b-2$.  These diagonals may have positive dimension even though the strict locus is finite, so the total B\'{e}zout degree cannot simply be read as the number of strict points.

We impose the $\Xi_q$ successively and saturate by the next form, as in \eqref{eq:flag}. For an ideal $I$ and an element $f$, the saturation is $I:f^\infty=\{h: f^rh\in I\text{ for some }r \geq 0\}$. The saturation removes the components supported on collision diagonals; its degree contribution at stage $r$ is $\beta_r$. The proof identifies the diagonals removed at that stage and shows that their multiplicities are products of the internal factors $\Psi(B)$ (cf. \Cref{thm:B}). The local argument uses a confluent Vandermonde calculation, complete-local freeness, the cluster estimate, and tame rescaling. This is a specified residual cutting procedure, rather than an identification with every version of the St\"{u}ckrad--Vogel construction.

\begin{example}\label[example]{ex:method-flag}
Returning to~\Cref{ex:method-mixed}, the two moment forms on $\PP^2$ have degrees $1$ and $2$, so their complete intersection has degree $2$. The adapted bipartition $\{\{1,2\},\{3,4\}\}$ gives a single collision point
$\Delta_\cP$. Its multiplicity is $\Psi(\{1,2\})\Psi(\{3,4\})=1$. The degree flag discards this point, leaving one strict point, in agreement with \Cref{ex:method-partitions}. In the mixed-order example above, the same two bipartitions have multiplicity $2$ each, so the degree flag instead removes $4$ from the B\'{e}zout degree $6$.
\end{example}

\noindent\emph{Families with a fixed resonance pattern.}
Finally, the \'{e}taleness of the residue map and the valuative collision estimate show that, over a connected Noetherian base on which $(M-1)!$ is invertible, the strict configuration scheme is finite \'etale when every subset sum is either identically zero or a unit (cf. \Cref{thm:C}). This condition fixes the adapted subsets throughout the base; merely requiring a subset sum to be a nonzero global section would not suffice.

\section{Algebraic preliminaries}\label{sec:prelim}

In this section, we collect certain standard observations that will be used throughout.

We use degrees of projective schemes in the following form; see \cite[Ch.~I, \S7]{Hartshorne}. Let $\cR = k[x_1,\dots,x_n]$ with the standard grading, and let $\mathcal{M}$ be a finitely generated graded $\cR$-module whose support in $\PP^{n-1}$ has dimension at most $d$. Its Hilbert polynomial has degree at most $d$. Let $\deg_d \mathcal{M}$ be $d!$ times the coefficient of $t^d$ in the Hilbert polynomial; for a homogeneous ideal $J$ such that $\Proj(R/J)$ has dimension at most $d$, and we write $\deg_d J = \deg_d(\cR/J)$. This is the usual degree when $\Proj(\cR/J)$ has dimension $d$, and zero when the dimension is smaller. A filtration of $\cR/J$ with quotients of the form $(\cR/\p)(\ell)$ (cf. \cite[Ch.~I, Prop.~7.4]{Hartshorne}) gives
\begin{equation}\label{eq:degree-cycle}
\deg_d J = \sum_Z \, \length\big((\cR/J)_{\p_Z}\big) \, \deg Z,
\end{equation}
where the sum runs over the irreducible components $Z$ of $\Proj(\cR/J)$ of dimension $d$, with homogeneous primes $\p_Z$. If $d \geq 1$ and $f \in \cR$ is homogeneous of degree $a \geq 1$ and a nonzerodivisor on $\cR/J$, comparing Hilbert polynomials in $0 \to (\cR/J)(-a) \xrightarrow{f} \cR/J \to \cR/(J+(f)) \to 0$ gives
\begin{equation}\label{eq:nzd-degree}
\deg_{d-1} (J+(f)) = a \, \deg_d J.
\end{equation}
Iterating this from $\deg_{n-1} \cR=1$ gives the B\'{e}zout theorem for complete intersections. Saturation is the algebraic form of taking a closure, and we use it constantly.

\begin{lemma}\label[lemma]{lem:saturation}
Let $I$ be an ideal of a Noetherian ring $\cR$ and $f \in \cR$. The following statements hold.
\begin{enumerate}[label=(\alph*)]
\item\label{sat:1} The kernel of the natural map $\cR \to (\cR/I)_f$ is $I:f^\infty$. Hence, $V(I:f^\infty)$ is the scheme-theoretic closure of $V(I)\cap D(f)$, and $f$ is a nonzerodivisor on $\cR/(I:f^\infty)$.
\item\label{sat:2} If $(\cR/I)_f$ is reduced, then $I:f^\infty$ is radical.
\item\label{sat:3} If $I\cR_f=I'\cR_f$ for an ideal $I'$, then $I:f^\infty=I':f^\infty$.
\item\label{sat:4} If $\cR \to \cR'$ is flat, then $(I:f^\infty) \cR' = I\cR':f^\infty$.
\end{enumerate}
\end{lemma}

\begin{proof}
The statement~\ref{sat:1} is immediate from the definitions, and~\ref{sat:2} and~\ref{sat:3} follow from it. For~\ref{sat:4}, $I:f^m$ is the preimage of the kernel of multiplication by $f^m$ on $\cR/I$, so flatness gives $(I:f^m)\cR' = I\cR':f^m$ for every $m$. Since both chains of ideals stabilize, we obtain~\ref{sat:4}.
\end{proof}

We need some facts about complete local rings. If $X$ is a reduced scheme of finite type over a field and $x\in X$, then $\cO_{X,x}$ is Nagata by \cite[Tag~0335]{Stacks}, so its completion $\widehat\cO_{X,x}$ is reduced by \cite[Tag~07NZ]{Stacks}; and $\dim \, \widehat\cO_{X,x} = \dim \, \cO_{X,x}$.

\begin{lemma}\label[lemma]{lem:finite-free}
Let $(A,\m)$ be a complete Noetherian local ring containing a field $K$ that maps isomorphically onto $A/\m$, and let $f\in\m$ be a nonzerodivisor with $A/fA$ of finite length. Then $t\mapsto f$ makes $A$ a free $K[[t]]$-module of rank $\dim_K(A/fA)$.
\end{lemma}

\begin{proof}
Set $d =\dim_K \,(A/fA)$. Since $A/fA$ is Artinian, $\m^q \subseteq (f)$ for some $q \geq 1$. As $(f) \subseteq \m$, the $f$-adic and $\m$-adic topologies coincide; thus $A$ is complete and separated in the $f$-adic topology. Choose lifts $a_1,\ldots,a_d\in A$ of a $K$-basis of $ A/fa$. Successively reducing modulo $f$ and lifting the coefficients gives, for every $a\in A$, an $f$-adically convergent expansion $a = \sum_{i=1}^d \, g_i(f)a_i$ with $g_i\in K[[t]]$. Hence, $K[[t]]^d \twoheadrightarrow A$ is a surjection of finite modules. Multiplication by $f$ is injective on $A$, so $A$ is torsion-free over the discrete valuation ring $K[[t]]$ and therefore free. Reducing a free basis modulo $t$ shows that its rank is $d$.
\end{proof}

\begin{lemma}\label[lemma]{lem:dvr}
Every one-dimensional Noetherian local domain admits an injective local homomorphism into a complete discrete valuation ring.
\end{lemma}

\begin{proof}
By the Krull--Akizuki theorem \cite[Thm.~11.7]{Matsumura}, the integral closure of the domain is Noetherian, normal, and one-dimensional, and it has a maximal ideal over the given one. Localization and completion yield the result.
\end{proof}

We also use the \emph{formal implicit function theorem}. Let $K$ be a field. Consider $H_1,\dots,H_n$ in $K[[\tau,y_1,\dots,y_n]]$ with $H_i(0,0)=0$ and $\det(\partial H_i/\partial y_j)(0,0) \neq 0$. Then there are unique $Y_1,\dots,Y_n\in\tau K[[\tau]]$ such that $H(\tau,Y(\tau))=0$ and $(H_1,\dots,H_n)=(y_1-Y_1,\dots,y_n-Y_n)$ in $K[[\tau,y]]$. The first assertion follows by successive approximation. For the second, write $H_i(\tau,Y+y')=\sum_j \, G_{ij}y'_j$; the matrix $(G_{ij})$ is invertible because $G_{ij}(0,0)=(\partial H_i/\partial y_j)(0,0)$. In particular, if $\cO$ is a complete local ring with a local homomorphism $K[[\tau]]\to\cO$, then $Y(\tau)$ is the only solution of $H(\tau,y)=0$ with entries in the maximal ideal of $\cO$.

The last lemma inverts the recursion in \Cref{sec:line}; it is a form of \cite[(4.8)]{Sugiyama2}. For a set partition $\cG$, we write $|\cG|$ for the number of its classes. Recall that the falling factorial polynomial is given by $(x)_r=x(x-1)\cdots(x-r+1)$ for integer $r \geq 1$ with $ (x)_0 = 1$; thus, for integers $a$ and $r \geq 0$, we write $(a)_r = a (a-1) \cdots (a-r+1)$ for $r \geq 1$ and $(a)_0 = 1$.

\begin{lemma}\label[lemma]{lem:coarsening}
Let $a_1,\dots,a_s$ be integers summing to $M$, and define $a_g = \sum_{i\in g} \, a_i$ for $g\subseteq[s]$. Then
\begin{equation}\label{eq:coarsening}
\sum_{\cG\text{ partition of }[s]} \, (M-1)_{|\cG|-1} \, \prod_{g\in\cG} \, (1-a_g)^{|g|-1} = \begin{cases} 1, & s=1,\\ 0, & s \geq 2.\end{cases}
\end{equation}
\end{lemma}

\begin{proof}
The case $s=1$ is trivial. For indeterminates $x_1,\dots,x_s$ and $1\le j\le s$, let
\[
\gamma_{s,j}(x) = \sum_{|\cG|=j} \, \prod_{g\in\cG}\, \Big(1-\sum_{i\in g}x_i\Big)^{|g|-1},
\]
a symmetric polynomial of degree at most $s-j$. Define $\Gamma_{s,j}\in\Z[X]$ by $\Gamma_{1,1} = 1$, $\Gamma_{s,j}=0$ unless $1 \leq j \leq s$, and $\Gamma_{s,j}=\Gamma_{s-1,j-1}+(j-X)\Gamma_{s-1,j}$ for $s\ge2$; it has degree at most $s-j$. We claim that $\gamma_{s,j}(x)=\Gamma_{s,j}(x_1+\dots+x_s)$. It is clear for $s=1$. For $s \geq 2$, set $x_s=0$. A partition of $[s]$ into $j$ classes either has $\{s\}$ as a class, which contributes a factor $1$, or arises by adding $s$ to one class $g$ of a partition of $[s-1]$ into $j$ classes, which multiplies the factor of $g$ by $1-\sum_{i\in g} \, x_i$; summed over the $j$ classes, this multiplies the product by $j-(x_1+\dots+x_{s-1})$. By induction, $\gamma_{s,j}$ and $\Gamma_{s,j}(\sum_ix_i)$ agree on $x_s=0$, hence, by symmetry, on every hyperplane $x_i=0$. Their difference is thus divisible by $x_1 \cdots x_s$ and has degree less than $s$, so it vanishes.

Now let $s \geq 2$, $x_i=a_i$ and $W_j=(M-1)_{j-1}$, so that $W_{j+1}=(M-j)W_j$. The left side of \eqref{eq:coarsening} is
\[
\sum_{j=1}^s \, W_j \Gamma_{s,j}(M) =\sum_{j=1}^{s-1} \, W_{j+1} \Gamma_{s-1,j}(M) - \sum_{j=1}^{s-1} \, (M-j)W_j \Gamma_{s-1,j}(M)=0 .\qedhere
\]
\end{proof}

\section{The residue map and moment equations}\label{sec:higher}

We first study the residue map for rational differentials with prescribed pole orders and a single zero at infinity. We establish its basic properties, including its behavior when poles collide and its \'{e}taleness on the space of strict configurations. We then derive the polynomial equations that define its fibers and compute the number of configurations when the prescribed residues have no vanishing proper subsums.

Fix $N \geq 2$ and $\mm = (m_1,\dots,m_N) \in \Z_{\ge1}^N$. For $A\subseteq[N]$, set $M_A=\sum_{i\in A}m_i$, its associated collision weight $w_A=M_A-1$, the excess pole orders in $A$ over simple poles:  $\delta_A=M_A-|A|$. We write $M=M_{[N]}$ and $\delta=\delta_{[N]}=M-N$.

We work over rings in which $(M-1)!$ is invertible; for a field this means that the characteristic is $0$ or at least $M$, and $k$ is such a field if $M\leq p$. A \emph{strict configuration} over such a field $K$ is a pair $(T,c)$ with $T\in K^N$ having distinct coordinates and $c\in K^\times$. It defines the differential
\[
\eta_{T,c}=\frac{c\,dZ}{Q_T(Z)}, \hspace{5pt} \text{\rm where } Q_T(Z)=\prod_{i=1}^N(Z-T_i)^{m_i}.
\]
The differential has a pole of order $m_i$ at $T_i$ and a zero of order $M-2$ at $\infty$. Write $\Res_{T_i}$ for the residue at $T_i$: if $g$ is a rational function regular at $T_i$, then $\Res_{T_i}g(Z)(Z-T_i)^{-m}dZ$ equals the coefficient of $U^{m-1}$ in the expansion of $g(T_i+U)$. In particular, $\Res_{T_i} \eta_{T,c}$ is a polynomial in $c$, the $T_j$, and the $(T_i-T_j)^{-1}$, and this defines residues over any ring in which the differences $T_i-T_j$ are units.

We recall the counting notation used below. For a nonempty subset $A \subseteq[N]$, write $\mathbf m_A=(m_i)_{i\in A}$ and $\mathbf e_A=(e_i)_{i\in A}$. When $\sum_{i\in A} \, e_i=0$, let $n_{\mathbf m_A}(\mathbf e_A)$ denote the number of affine-equivalence classes of labeled configurations with these pole orders and residues. The affine group acts on strict configurations via $T_i\mapsto aT_i+b$, $c\mapsto a^{M-1}c$. The action is free and preserves residues, and each orbit contains exactly one configuration with $T_1=0$ and $T_2=1$. Thus, $n_\mm(\e)$ counts the strict configurations over $k$ with $T_1=0$, $T_2=1$ and residues $\e$. For an adapted subset $A$, we write $n(\e_A)$ for the count associated with the labels in $A$ and their orders and residues, and set
\[
\Psi(A)=w_A\,n(\e_A),\qquad \Upsilon(A)=(M_A-1)_{|A|-1}=\frac{(M_A-1)!}{(M_A-|A|)!},
\]
where \(M_A=\sum_{i\in A}m_i\), \(w_A=M_A-1\), and \((x)_r\) denotes the falling factorial.

The following two-pole computation will be used repeatedly for the blocks of adapted partitions. The normalized configuration is unique even when the poles have higher orders.

\begin{lemma}\label[lemma]{lem:two-poles}
Let $N=2$, $m_1+m_2=M\leq p$ and $e\in k^\times$.
There is exactly one pair $(T,c)$ with $T=(0,1)$ for which
$\eta_{T,c}$ has residues $e$ and $-e$ at $0$ and $1$.
When $M=2$, this differential has no zeros.
\end{lemma}

\begin{proof}
The residue of $dZ/(Z^{m_1}(Z-1)^{m_2})$ at $0$ equals the coefficient of $Z^{m_1-1}$ in $(Z-1)^{-m_2}$, namely $(-1)^{m_2} \, \binom{M-2}{m_1-1}$. This is nonzero in $k$ because $M-2<p$. Thus the prescribed residue $e$ determines a unique nonzero amplitude $c$. By the residue theorem, the residue at $1$ is $-e$ because the differential is regular at infinity.
\end{proof}

\begin{lemma}\label[lemma]{lem:obstruction}
Let $K$ be a field, let $y_1,\dots,y_s\in K$ be distinct, $s\ge2$, let $M_1,\dots,M_s\ge1$ have sum $M$, and suppose that $(M-1)!\ne0$ in $K$. Then $dZ/\prod_j(Z-y_j)^{M_j}$ has a nonzero residue.
\end{lemma}

\begin{proof}
Call the differential $\eta$ and assume all its residues vanish. Since a pole with zero residue has order at least $2$, each $M_j \geq 2$. Because $\eta$ is regular at $\infty$, its partial fraction expansion is $\sum_j \, \sum_{2 \leq \ell \leq M_j} \, \alpha_{j\ell}(Z-y_j)^{-\ell}dZ$, with $\alpha_{jM_j}\ne0$. For each term, $\ell-1\leq M-2$ and is therefore invertible in $K$, so $\eta=df$, where $f=\sum \, \alpha_{j\ell} (Z-y_j)^{1-\ell}/(1-\ell)$. This $f$ vanishes at $\infty$ and has degree $\sum_j \, (M_j-1) =M-s \leq M-2$. Its order $\epsilon$ at $\infty$ satisfies $1 \leq \epsilon \leq M-2$, so $\epsilon \neq 0$ in $K$, and $df$ vanishes there to order $\epsilon-1 \leq M-3$. But $\eta$ vanishes to order $M-2$ there, a contradiction.
\end{proof}

The bound on $M$ excludes a characteristic-$p$ phenomenon: a differential with a unique zero at infinity can have several poles, each with zero residue. Indeed, since $d(Z^p-Z)=-dZ$, the exact differential $\frac{dZ}{(Z^p-Z)^2}=d\left(\frac{1}{Z^p-Z}\right)$ has $p$ double poles at the elements of $\mathbf{F}_p$, each with zero residue, and a unique zero of order $2p-2$ at infinity. Its total pole order is $M = 2p$, which lies outside the first band (recall that the first band means $M \leq p$). Thus, beyond the first band, the prescribed pole orders and the single-zero condition alone do not ensure nonzero residues.

The next lemma controls the residue sums over a cluster of poles that come together in a family. Let $\cO$ be a discrete valuation ring with maximal ideal $\m$, fraction field $L$, and residue field $\kappa$. Write $\bar{x}$ for the reduction of $x\in\cO$. Consider the differential \begin{equation}\label{eq:cluster-form}
\eta= \frac{aG(U)\,dU}{F(U)\prod_{j\in J} \, (U-u_j)^{m_j}},
\end{equation}
where $a\in L^\times$, the $u_j\in\cO$ are distinct, $m_j \geq 1$, and $F, G \in\cO[U]$ have constant nonzero reductions $\bar{F} = f_0$, $\bar G=g_0$ in $\kappa[U]$ which lie in $\kappa^\times$. We call $a$ the \emph{amplitude}. The \emph{clusters} of $J$ are the fibers of $j\mapsto\bar u_j$.

\begin{lemma}\label[lemma]{lem:cluster}
Under the above notation, assume that $(M_J-1)! \neq 0$
in $\kappa$ (where $M_J = \sum_{j\in J} \, m_j$) and that $J$ has at least two clusters. Then, for every cluster $C$,
\[
\sum_{j\in C} \, \Res_{u_j} \eta =a \, h_C\hspace{5pt}\text{with}\hspace{3pt} h_C\in\cO, \hspace{5pt} \text{\rm and } \bar{h}_C = \frac{g_0}{f_0} \Res_{\bar u_C} \frac{dU}{\prod_{C'} \, (U-\bar u_{C'})^{M_{C'}}},
\]
where the product runs over all clusters. Moreover, $h_C$ is a unit for at least one cluster $C$. Consequently, if all residues of $\eta$
at the $u_j$ belong to $\cO$, then $a\in\cO$.
\end{lemma}

\begin{proof}
Put $Q=\prod_{j\in J}(U-u_j)^{m_j}$ and, for a cluster $C$, $Q_C=\prod_{j\in C}(U-u_j)^{m_j}$. Since $\bar{F} = f_0 \in\kappa^\times$, the image of $F$ in the finite free $\cO$-algebra $\cO[U]/(Q)$ is a unit. Let $F^* \in\cO[U]$, of degree less than $M_J$, represent $GF^{-1}$ in this algebra. Its reduction is the constant polynomial $g_0/f_0$. Writing $FF^* = G+ QH$, we have $\eta = aF^* \, dU/Q - aH \, dU/F$, and the second term is regular at every $u_j$ because $F(u_j)$ is a unit. So the residues of $\eta$ at the $u_j$ are those of $aF^*\,dU/Q$.

The polynomials $Q_C$ are monic and pairwise comaximal in $\cO[U]$, because their reductions are powers of distinct linear polynomials. By the Chinese remainder theorem and comparison of degrees, $F^*/Q = \sum_C \, E_C/Q_C$ with $E_C \in\cO[U]$ of degree less than $M_C$. The differential $E_C \, dU/Q_C$ is regular at the roots of $Q_{C'}$ for $C'\ne C$, and the sum of its residues at the roots of $Q_C$ is minus its residue at $\infty$, which is the coefficient $h_C$ of $U^{M_C-1}$ in $E_C$, because $Q_C$ is monic. This proves the formula for the sum, with $h_C \in \cO$. These constructions commute with reduction modulo $\m$. Since $\overline{F^*}=g_0/f_0$, the same calculation over $\kappa$ gives
\[
\bar{h}_C = \frac{g_0}{f_0} \Res_{\bar u_C} \frac{dU}{\prod_{C'} \, (U-\bar u_{C'})^{M_{C'}}}.
\]
By \Cref{lem:obstruction}, at least one of these residues is nonzero. Thus $h_C$ is a unit for some cluster $C$. If all residues of $\eta$ at the $u_j$ are integral, then $ah_C\in\cO$ for this cluster, and therefore $a\in\cO$.
\end{proof}

Inside a cluster $C$ with at least two elements, we may rescale. Choose $j_0, j_1\in C$ such that $s=u_{j_1}-u_{j_0}$ has the least valuation among the differences of elements of $C$, and put $U=u_{j_0}+sU'$ and $u'_j=(u_j-u_{j_0})/s$ for $j\in C$. Then $v(s)>0$, the $u'_j$ lie in $\cO$ and take at least the two distinct reductions $0$ and $1$, and a direct substitution gives
\begin{equation}\label{eq:rescale}
\eta = \frac{a\,s^{-w_C} \,G(u_{j_0}+sU')\,dU'}{F'(U') \prod_{j\in C} \, (U'-u'_j)^{m_j}}, \hspace{5pt} \text{\rm with } F'(U')=F(u_{j_0}+sU') \prod_{j\in J\setminus C} \, (u_{j_0}-u_j+sU')^{m_j}.
\end{equation}
Here $F'$ has a constant nonzero reduction $\overline{F'} = f_0 \prod_{j\notin C} \,  (\bar u_{j_0}-\bar u_j)^{m_j} \in\kappa^\times$, while $\overline{G(u_{j_0}+sU')}=g_0$. Thus \eqref{eq:rescale} is again of the form \eqref{eq:cluster-form}, with amplitude $as^{-w_C}$. Applying \Cref{lem:cluster} to it gives:

\begin{corollary}\label[corollary]{cor:estimate}
In the situation of \Cref{lem:cluster}, if all residues of $\eta$ at the $u_j$ lie in $\cO$ and $C$ is a cluster with at least two elements, then $v(a)\ge w_C\,v(s)>0$, where $s$ is a difference of minimal valuation in $C$.
\end{corollary}

We apply this to strict configurations over $L$. Given $(T,c)$, choose $i\ne j$ such that $v(T_j-T_i)$ is minimal, and change coordinates via $Z\mapsto(Z-T_i)/(T_j-T_i)$. We call the result an \emph{integral affine representative} of $(T,c)$. In this normalization, all $T_i$ lie in $\cO$, take at least two reductions, and $\eta_{T,c}$ is of the form \eqref{eq:cluster-form} with $F=G=1$ and amplitude $c$. Two integral affine representatives differ by an affine map with unit slope and integral translation, so the partition of $[N]$ according to the reductions of the $T_i$ and the valuation of $c$ do not depend on the choice. Over the complex numbers, the local unramifiedness of the residue map in the one-zero stratum follows from period coordinates: in genus zero the absolute periods are determined by the residues, and with only one zero there are no relative periods; see \cite[Theorem~1.2]{GendronTahar} and \cite[Section~2.6]{ChenPrado}. We give an elementary algebraic proof that works over any ring in which $(M-1)!$ is invertible. In particular, it applies in the first band in characteristic $p$, including at resonant residue vectors.

\begin{proposition}\label[proposition]{prop:etale}
Let $E$ be a ring in which $(M-1)!$ is invertible. Set $T_1=0,\, T_2=1$, and $\mathfrak D=\prod_{i<j}(T_i-T_j)$. Consider the scheme
\[
\cH_{\mm,E} = \Spec E[T_3,\dots,T_N,c,c^{-1},\mathfrak D^{-1}].
\]
Let $\cV_E\subseteq\A^N_E$ be the hyperplane $\sum_ie_i=0$. Then the morphism
\[
\Res \colon \cH_{\mm,E}\to\cV_E,
\]
given by $(T,c)\mapsto(\Res_{T_i}\eta_{T,c})_i$, is \'{e}tale.
\end{proposition}

\begin{proof}
The source of the map is open in $\A_E^{N-1}$, and the target hyperplane is isomorphic to $\A_E^{N-1}$. Thus $\Res$ is \'{e}tale if its Jacobian determinant is a unit, and this can be tested at points with values in fields. Let $K$ be a field in which $(M-1)! \neq 0$, and let $(T,c)$ be a $K$-point of $\cH_{\mm, E}$. A tangent vector $(\dot T,\dot c)$ with $\dot T_1=\dot T_2=0$ gives the first-order variation
\[
\dot\eta = \Big(\dot c +c \sum_i \, \frac{m_i\dot T_i}{Z-T_i}\Big) \frac{dZ}{Q_T}
\]
of $\eta_{T,c}$, and the variation of the residue at $T_i$ is $\Res_{T_i}\dot\eta$, since derivatives of rational functions have no residues. Suppose that all these residues vanish. The poles of $\dot\eta$ have orders at most $m_i + 1 \leq M$, and $\dot\eta$ vanishes to order at least $M-2$ at $\infty$. Integrating the partial fraction expansion as before is valid because each required divisor is at most $m_i \leq M-1$ and is invertible in $K$; we get $\dot\eta =df$ with $f=R/Q_T$ and $\deg R < M$. If $R$ had degree $d \geq 2$, then $f$ would vanish at $\infty$ to the order $M-d \in[1,M-2]$, and $df$ to the order $M-d-1 < M-2$, which is impossible. So $R = \alpha Z+\beta$, and using $Q_T'/Q_T = \sum_i \, m_i/(Z-T_i)$,
\[
df = \Big((1-M)\alpha-\sum_i \, \frac{m_i(\alpha T_i+\beta)}{Z-T_i}\Big)\frac{dZ}{Q_T}.
\]
Comparing with $\dot\eta$, and using that the $m_i$ are invertible, gives $\dot c=(1-M)\alpha$ and $\dot T_i=-(\alpha T_i+\beta)/c$ for all $i$. For $i=1,2$ this forces $\beta=0$ and then $\alpha=0$, so $\dot T=0$ and $\dot c=0$. Hence, the Jacobian matrix is invertible at $(T,c)$.
\end{proof}

For a zero-sum $\e\in(k^\times)^N$ and $M \leq p$, consider
\[
\cX_\e=\Res^{-1}(\e)\subseteq\cH_{\mm,k}.
\]
By \Cref{prop:etale}, it is \'{e}tale over $k$, hence a finite reduced scheme, and it has $n_\mm(\e)$ points. This is the first assertion of \Cref{thm:A}. In particular, $n_\mm(\e)$ does not change when $k$ is replaced by a larger algebraically closed field.

We now describe $\cX_\e$ by homogeneous equations in the poles alone. Let $E$ be a ring where $(M-1)!$ is invertible, let $\e \in E^N$ have sum zero, and let $T \in E^N$; the coordinates of $T$ may coincide. We expand rational functions in $E((Z^{-1}))$ and set the following:
\[
F_\nu(T) = \sum_{i=1}^N \, e_i T_i^\nu, \hspace{5pt} \Lambda_T = \sum_{\nu=1}^{M-1} \, \frac{F_\nu(T)}{\nu} Z^{-\nu}, \hspace{5pt}  \tilde Q_T(Z) = \prod_{i=1}^N \, (Z-T_i)^{m_i-1} = \sum_{j=0}^{\delta} \, (-1)^j \sigma_j Z^{\delta-j}.
\]
The truncation of $\Lambda_T$ is forced on us, since $1/\nu$ may not make sense for $\nu \geq M$. For $1\leq q \leq N-1$ let $\Xi_q(T)$ be the coefficient of $Z^{-q}$ in $\tilde Q_T\Lambda_T$, that is,
\begin{equation}\label{eq:Xi}
\Xi_q = \sum_{j=0}^{\delta} \, (-1)^j\sigma_j\,\frac{F_{\delta+q-j}}{\delta+q-j},
\end{equation}
where the indices of the moments lie between $q$ and $M-1$. So $\Xi_q$ is a form of degree $\delta+q$ in $T$, and $\Xi_q = F_q/q$ for simple poles. Let $R_T$ be the polynomial part of $\tilde{Q}_T\Lambda_T$, which has degree less than $\delta$, and put
\[
f_T = \frac{R_T}{\tilde Q_T}, \hspace{5pt} \omega_T = \Big(\sum_{i=1}^N \, \frac{e_i}{Z-T_i}+f_T'(Z)\Big)dZ.
\]
Since $\tilde Q_T'/\tilde Q_T = \sum_i \, (m_i-1)/(Z-T_i)$, the product $P_T=Q_T\,\omega_T/dZ$ is a polynomial. For simple poles $f_T=0$ and $\omega_T=\omega_{\e,T}$. As before, a subset $B$ is adapted if $e_B:=\sum_{i\in B}e_i$ vanishes. The \emph{equality partition} of $T$ is the partition of $[N]$ according to equal coordinates.

The next lemma is needed to control how configurations degenerate when the residues vary. It shows that the limiting collision blocks must be adapted and that each block has a single collision scale, with no further nested collisions.

\begin{lemma}\label[lemma]{lem:omega}
With $E$, $\e$ and $T$ as above, the following statements hold.
\begin{enumerate}[label=(\alph*)]
\item\label{omega:1} We have $P_T = \sum_{q=1}^{N-1} \, p_q Z^{N-1-q}$, where $p_q=(\delta+q)\,\Xi_q(T)+\sum_{q'<q}c_{q,q'}(T)\,\Xi_{q'}(T)$ for polynomials $c_{q,q'}\in\Z[T_1,\dots,T_N]$ that are homogeneous of degree $q-q'$ and do not depend on $\e$.
\item\label{omega:2} Let $0\le j\le N-1$. If $\Xi_1(T)= \dots= \Xi_j(T)= 0$, then $\omega_T$ vanishes to order at least $\delta+j$ at $\infty$, so $\deg P_T \leq N-2-j$. If moreover $j \leq N-2$, the coefficient of $Z^{N-2-j}$ in $P_T$ is $(\delta+j+1)\,\Xi_{j+1}(T)$, and if $j=N-1$, then $\omega_T=0$. Conversely, if $\sum_i \, e_i\,dZ/(Z-T_i)+df$ vanishes to order at least $\delta+j$ at $\infty$ for some $f=R/\tilde Q_T$ with $\deg R < \delta$, then $\Xi_1(T) = \dots = \Xi_j(T)=0$.
\item\label{omega:3} Let $E$ be a field, and let $y_1,\dots,y_s$ be the distinct values of the $T_i$, with classes $B_1,\dots,B_s$. Then $\omega_T$ has at $y_l$ a pole of order at most $\delta_{B_l}+1$ with residue $e_{B_l}$, and no other pole in $\A^1$. Moreover, $\omega_T=0$ if and only if the equality partition of $T$ is adapted, and then $\Xi_q(T)=0$ for all $q\le N-1$. If $\Xi_1(T)=\dots=\Xi_j(T)=0$ and $\omega_T\neq 0$, then $\omega_T= P\,dZ/\prod_l \, (Z-y_l)^{\delta_{B_l}+1}$ with $0 \leq \deg P \leq s-j-2$.
\end{enumerate}
\end{lemma}

\begin{proof}
Write $\tilde Q_T \Lambda_T = R_T+ \sum_{q\geq 1} \, c_qZ^{-q}$ so that $c_q = \Xi_q(T)$ for $q \leq N-1$, and let $d_\nu$ be the coefficient of $Z^{-\nu}$ in $\Lambda_T - f_T = \tilde{Q}_T^{-1} \sum_{q \geq 1} \, c_qZ^{-q}$. Since $\tilde{Q}_T^{-1} = Z^{-\delta} \big(1+ \sum_{i\geq 1} \, \alpha_iZ^{-i}\big)$ with $\alpha_i \in \Z[T]$ homogeneous of degree $i$, we get $d_\nu=0$ for $\nu \leq \delta$ and $d_{\delta+q} = c_q+ \sum_{q' < q}\, \alpha_{q-q'} c_{q'}$. On the other hand, $\sum_i \, e_i/(Z-T_i) = \sum_{\nu \geq 1} \, F_\nu(T) Z^{-\nu-1}$ because $F_0 = 0$. Thus, the coefficient of $Z^{-\nu-1}$ in $\omega_T/dZ$ is $\nu d_\nu$ for $\nu \leq M-1$.

As $\omega_T/dZ = O(Z^{-\delta-2})$ and $Q_T$ is monic of degree $M$, the polynomial $P_T$ has degree at most $N-2$. Write $Q_T=Z^M\sum_{i\ge0}\pi_iZ^{-i}$ with $\pi_0=1$ and $\pi_i$ homogeneous of degree $i$. The coefficient of $Z^{N-1-q}$ in $P_T$ is $\sum_{0\leq i<q} \, \pi_i(\delta+q-i) d_{\delta+q-i}$, which only involves $d_\nu$ with $\nu\leq M-1$. Substituting the formula for $d_{\delta+q}$ gives~\ref{omega:1}.

By the formula for $d_{\delta+q}$, we have $d_\nu=0$ for $\nu\le\delta+j$, and $d_{\delta+j+1}=\Xi_{j+1}(T)$ if $j\le N-2$. So $\omega_T/dZ=O(Z^{-\delta-j-2})$, and the direct assertions follow because $Q_T$ is monic of degree $\delta+N$. For the converse, write $f=\sum_{\nu\ge1}f_\nu Z^{-\nu}$. The order condition says $\nu f_\nu=F_\nu(T)$, that is $f_\nu=F_\nu(T)/\nu$, for $\nu\le\delta+j$. Since $f\tilde Q_T=R$ is a polynomial, its coefficient of $Z^{-q}$ vanishes, and for $1\le q\le j$ this coefficient is $\sum_i(-1)^i\sigma_if_{\delta+q-i}=\Xi_q(T)$. This concludes~\ref{omega:2}.

We now prove~\ref{omega:3}. Here $\tilde Q_T=\prod_l \, (Z-y_l)^{\delta_{B_l}}$, so $f_T'$ has at $y_l$ a pole of order at most $\delta_{B_l}+1$ and no residue, while $\sum_i \, e_i/(Z-T_i)$ has at most a simple pole with residue $e_{B_l}$. If $\omega_T=0$, all $e_{B_l}$ vanish. If they all vanish, then $F_\nu(T) = \sum_l \, e_{B_l} y_l^\nu = 0$ for every $\nu$, so $\Lambda_T = 0$ and $\omega_T$ and all $\Xi_q(T)$ vanish. Finally, the denominator $\prod_l \, (Z-y_l)^{\delta_{B_l}+1}$ has degree $\delta+s$, and by~\ref{omega:2}, $\omega_T$ vanishes to order at least $\delta+j$ at $\infty$, which bounds $\deg P$.
\end{proof}

By~\ref{omega:3} of the above, a point at which $\omega_T\ne0$ and $\Xi_1,\dots,\Xi_j$ vanish has at least $j+2$ distinct coordinates. In other words:
\begin{equation}\label{eq:collision}
\text{\begin{minipage}{0.84\textwidth}if $\Xi_1(T) =\dots =\Xi_j(T) =0$ over a field and the $T_i$ take at most $j+1$ distinct values, then the equality partition of $T$ is adapted.\end{minipage}}
\end{equation}
For simple poles, this is \cite[Lemma~3.13]{Henrio}. All these statements hold for any label set $A \subseteq [N]$ with $e_A=0$ in place of $[N]$, with its own pole orders and residues.

\begin{proposition}\label[proposition]{prop:moment-form}
Let $E$ be a ring in which $(M-1)!$ is invertible. Let $\e \in (E^\times)^N$ have sum zero, and let $T \in E^N$ with $T_i-T_j \in E^\times$ for $i \neq j$. There is $c \in E^\times$ with $\Res_{T_i} \eta_{T,c} = e_i$ for all $i$ if and only if $\Xi_1(T) = \dots = \Xi_{N-2}(T) = 0$. Then $c$ is unique,
\begin{equation}\label{eq:amplitude}
c=(M-1)\,\Xi_{N-1}(T), \hspace{5pt} \text{\rm and } \omega_T = \eta_{T,c}.
\end{equation}
\end{proposition}

\begin{proof}
Suppose that $c$ exists. The differential $\eta_{T,c}-\sum_ie_i\,dZ/(Z-T_i)$ has zero residues and poles of order at most $m_i$ at $T_i$, so integrating its partial fraction expansion term by term, which divides by integers at most $M-2$, shows that it equals $df$ with $f = R/\tilde{Q}_T$ and $\deg R < \delta$. Since $\eta_{T,c}$ vanishes to order $M-2 = \delta+N-2$ at $\infty$, the converse part of \Cref{lem:omega}~\ref{omega:2} gives $\Xi_q(T)=0$ for $q \leq N-2$. If $\rho_1$ is the residue of $dZ/Q_T$ at $T_1$, then $c\rho_1 = e_1$ is a unit, so $\rho_1$ is a unit and $c$ is unique.

Conversely, suppose that the $\Xi_q(T)$ with $q \leq N-2$ vanish. By \Cref{lem:omega}~\ref{omega:2} with $j=N-2$, $P_T$ is the constant $c=(M-1)\Xi_{N-1}(T)$, so $\omega_T = c\,dZ/Q_T$. Its residues are the $e_i$, because $f_T'$ has none, and $c\rho_1=e_1$ shows that $c$ is a unit.
\end{proof}

In what follows, remove the translations by putting the first pole at the origin. For $M \leq p$ and zero-sum $\e \in (k^\times)^N$, let $\cR = k[T_2,\dots,T_N]$, $\Xi_q$ be the image of $\Xi_q$ under $T_1 \mapsto 0$, and define the \emph{scheme of configurations} and its strict part by
\[
X_\e = \Proj \cR/(\Xi_1,\dots,\Xi_{N-2}) \subseteq \PP^{N-2}, \hspace{5pt} \text{\rm and } U_\e = X_\e \cap D_+(\mathfrak{D}).
\]
A point of $\PP^{N-2}$ is a configuration $(0,T_2,\dots,T_N)$, not all zero, up to scaling. On $U_\e$, we have $T_2 \neq 0$, and the chart $T_2=1$ identifies $U_\e$ with $\cX_\e$ by \Cref{prop:moment-form}, whose construction is functorial in $E$. So
\begin{equation}\label{eq:strict}
U_\e \cong \cX_\e \ \text{ \rm is finite and reduced, and }\ n_\mm(\e) = \#U_\e(k).
\end{equation}

Call $\e$ \emph{nonresonant} if $[N]$ is its only nonempty adapted subset.

\begin{proposition}\label[proposition]{prop:nonresonant}
If $M \leq p$ and $\e$ is nonresonant, then
\[
n_\mm(\e) = (M-2)_{N-2} = \frac{(M-2)!}{(M-N)!}.
\]
\end{proposition}

\begin{proof}
For $N=2$, the assertion is \Cref{lem:two-poles}. Let $N\ge3$. A point of $X_\e$ has $T \neq 0$ and $T_1=0$, so its coordinates take at least two values. By~\eqref{eq:collision} with $j=N-2$ and nonresonance, they take $N$ values. Thus $X_\e = U_\e$, which is finite and reduced by~\eqref{eq:strict}. By Krull's height theorem, every component of the affine cone over $X_\e$, defined by $N-2$ equations in $\A^{N-1}$, has dimension at least one. Since $X_\e$ is finite, the dimension is one. Hence $\Xi_1,\dots,\Xi_{N-2}$ is a regular sequence in the Cohen--Macaulay ring $\cR$; see \cite[Thm.~17.4]{Matsumura}. Then~\eqref{eq:nzd-degree} gives $\deg X_\e = \prod_{q=1}^{N-2} \, (\delta+q)=(M-2)!/(M-N)!$. By~\eqref{eq:degree-cycle}, this degree equals the number of points of $X_\e$.
\end{proof}

For simple poles, this argument is already in \cite{Sugiyama1}. In general, it provides an algebraic proof, valid over any algebraically closed field in which $(M-1)!$ is invertible, of the degree of the isoresidual map, which Gendron and Tahar computed using flat geometry in \cite[Thm.~1.2]{GendronTahar}.

\section{Degeneration along a general line of residues}\label{sec:line}
We prove the counting formula by deforming the prescribed residues along a general line. The generic fiber has no vanishing proper residue subsums, so its number of configurations is known. We determine which configurations remain strict in the special fiber and which degenerate via pole collisions. Counting the latter gives a recursion for the desired number.

Throughout, $M \leq p$ and $\e \in (k^\times)^N$ is arbitrary with sum zero. Since $k$ is infinite, we can choose $g \in k^N$ with $\sum_i \, g_i=0$ and $g_A \coloneqq \sum_{i\in A} \, g_i \neq 0$ for every nonempty proper subset $A$ of $[N]$. Let $t$ be an indeterminate, $\bar{K}$ an algebraic closure of $k((t))$, and $\e(t)=\e + t\,g$. A nonempty proper subsum $e_A+tg_A$ of $\e(t)$ is nonzero, so $\e(t)$ is nonresonant. By \Cref{prop:nonresonant} over $\bar{K}$, there are exactly $(M-2)_{N-2}$ orbits of strict configurations over $\bar{K}$ with residues $\e(t)$. Each is defined over a finite extension $L$ of $k((t))$; let $\cO$ be its valuation ring, with maximal ideal $\m$, residue field $k$, and valuation $v$ normalized by $v(t)=1$. The partition of $[N]$ determined by the reductions of the poles in an integral affine representative is the \emph{type} of the orbit.

\begin{lemma}\label[lemma]{lem:normal-form}
Let $(T,c)$ be an integral affine representative of a strict configuration over $L$ with residues $\e(t)$, of type $\cP$. Then either $\cP$ is the partition into singletons, $c \in \cO^\times$, and the reduction $(\bar{T},\bar{c})$ is a strict configuration over $k$ with residues $\e$; or $\cP$ is adapted, has at least two blocks, and
\begin{enumerate}[label=(\alph*)]
\item\label{normal:1} $v(c)=1$;
\item\label{normal:2} for each block $B$, $v(c)=w_B\,v(s_B)$, where $s_B$ is a difference of least valuation inside $B$;
\item\label{normal:3} for each block $B$ and $i_0\in B$, the points $(T_i-T_{i_0})/s_B$, $i\in B$, have distinct reductions.
\end{enumerate}
\end{lemma}

\begin{proof}
All residues lie in $\cO$, so $c\in\cO$ by \Cref{lem:cluster}. If $\cP$ consists of singletons, then $c\,h_{\{i\}}=e_i+tg_i$ is a unit for every $i$, so $c$ is a unit and the reduction is strict with residues $\e$. Otherwise some block has two elements, and $v(c)>0$ by \Cref{cor:estimate}. For every block $B$, $c\,h_B=e_B+tg_B$, so $e_B=0$: the type is adapted, and since every $e_i\ne0$, each block has at least two elements. An integral affine representative has at least two reductions, so every block is proper, and $c\,h_B=tg_B$ with $g_B \neq 0$. Choosing $B$ with $h_B$ a unit gives $v(c)=1$.

For~\ref{normal:2}, rescale a block $B$ as in \eqref{eq:rescale}; the amplitude becomes $a=c\,s_B^{-w_B}$, and $v(a)\ge0$ by \Cref{cor:estimate}. Suppose $v(a)>0$. Then every cluster $C$ of the rescaled points satisfies $e_C+tg_C=a\,h_C\in\m$, so $e_C=0$ and $a\,h_C=tg_C$, with $g_C\ne0$ because $C$ is proper. For a cluster with $h_C$ a unit this gives $v(a)=1=v(c)$, whence $w_Bv(s_B)=0$, contradicting $v(s_B)>0$. So $v(a)=0$, which is~\ref{normal:2}. For~\ref{normal:3}, if a cluster $C$ of the rescaled points had two elements, \Cref{cor:estimate}, applied to the rescaled differential, would give $v(a)>0$.
\end{proof}

The general direction $g$ ensures that every adapted block residue sum vanishes to first order in $t$. It excludes nested collisions, while the pole separations in different blocks can have distinct valuations $1/w_B$. The next proposition counts the orbits of each type. Its proof separates the limiting configuration of the collapsed poles from the internal configurations of each block. After a tame base change, the residue equations form a system with invertible Jacobian, so every limiting solution lifts uniquely.

\begin{proposition}\label[proposition]{prop:branches}
Let $\cP$ be an adapted partition with $b \geq 2$ blocks. The number of orbits of strict configurations over $\bar{K}$ with residues $\e(t)$ and type $\cP$ is
\[
(M-2)_{b-2} \prod_{B\in\cP} \, \Psi(B).
\]
\end{proposition}

\begin{proof}
Let $B_1, \dots, B_b$ be the blocks. Choose a representative $o_j \in B_j$ of each block, and normalize orbits by $T_{o_1}=0$, $T_{o_2}=1$. Write $w_j = w_{B_j}$, and let $\lambda = \text{\rm lcm}(w_1, \dots, w_b)$ and $\lambda_j = \lambda/w_j$ (since $w_j \leq M-1 < p$, $\lambda$ is prime to $p$). Fix $\tau \in \bar{K}$ with $\tau^\lambda = t$, and attach the following coordinates to a configuration:
\[
y_j=T_{o_j}, \hspace{5pt} z_i=\frac{T_i-y_j}{\tau^{\lambda_j}}\ \text{\rm for } i \in B_j,\hspace{5pt} \gamma=\frac{c}{t}.
\]

\emph{Step 1: the type in these coordinates.} A configuration in this normalization has type $\cP$ if and only if the $y_j$, $z_i$, and $\gamma$ are integral, the $\bar y_j$ are distinct, the $\bar z_i$ are distinct within each block, and $\bar\gamma\ne0$. Indeed, if these conditions hold, the poles are integral, and $T_{o_1}=0$ and $T_{o_2}=1$ have distinct reductions, so the normalization is integral and the type is $\cP$. Conversely, for a configuration of type $\cP$, the change from an integral affine representative to this normalization has unit slope and integral translation, because $T_{o_1}$ and $T_{o_2}$ have distinct reductions, and it multiplies $c$ by a unit. \Cref{lem:normal-form} gives $v(c)=1$ and $v(s_{B_j})=1/w_j=v(\tau^{\lambda_j})$, so $\gamma$ is a unit and the $z_i$ are integral with distinct reductions within each block.

\emph{Step 2: the equations.} The unknowns are the $y_j$ with $j\ge3$, the amplitude $\gamma$, and the $z_i$ with $i\notin\{o_1,\dots,o_b\}$, while $z_{o_j}=0$: these are $(b-2)+1+(N-b)=N-1$ in total. As equations, we take the $b-1$ residue sums over $B_1,\dots,B_{b-1}$ and the $N-b$ residues at the poles $T_i$ with $i\notin\{o_1,\dots,o_b\}$. Since all residues sum to zero and so do the $e_i+tg_i$, these $N-1$ conditions are equivalent to $\Res_{T_i}\eta_{T,c}=e_i+tg_i$ for all $i$. The sums over blocks are computed as in the proof of \Cref{lem:cluster}, using the Chinese remainder theorem over the ring obtained from $k[\tau,(y_j),(z_i)]$ by inverting the pairwise resultants of the factors $\prod_{i\in B_j}(Z-y_j-\tau^{\lambda_j}z_i)^{m_i}$: the sum of the residues over $B_j$ is $t\gamma\,h_j$, where $h_j$ is a regular function whose value at $\tau=0$ is the residue at $y_j$ of $dZ/\prod_{l}(Z-y_l)^{M_{B_l}}$. Since $e_{B_j}=0$, the equation $t\gamma\,h_j=tg_{B_j}$ is equivalent, off $\tau=0$, to $\gamma\,h_j=g_{B_j}$. For a residue inside a block $B_j$, we use the coordinate $Z=y_j+\tau^{\lambda_j}W$. As $\lambda_jw_j=\lambda$, the powers of $\tau$ cancel, and
\[
\eta_{T,c} = \frac{\gamma \, dW}{G_j(W) \prod_{i\in B_j} \, (W-z_i)^{m_i}}, \hspace{5pt} G_j(W)=\prod_{l\neq j} \, \prod_{i\in B_l} \, \big(y_j-y_l+\tau^{\lambda_j}W-\tau^{\lambda_l}z_i\big)^{m_i}.
\]
So the residue at $T_i$ is a regular function of $\tau$ and the unknowns wherever the $z_{i'}$, $i'\in B_j$, are distinct and $G_j(z_i)$ is invertible. At $\tau = 0$, $G_j$ is the constant $\prod_{l\neq j} \, (y_j-y_l)^{M_{B_l}}$

\emph{Step 3: the limit system.} At $\tau=0$, the equations decouple. The block equations state that $\gamma\,dZ/\prod_j(Z-y_j)^{M_{B_j}}$ has residues $(g_{B_j})_j$. This is a differential with pole orders $(M_{B_j})_j$, total order $M$, and the vector $(g_{B_j})_j$ is nonresonant for it because a nonempty proper union of blocks has nonzero $g$-sum. By \Cref{prop:nonresonant}, there are $(M-2)_{b-2}$ solutions with distinct $y_j$ and $\gamma\ne0$. For each such solution and each $j$, the internal equations state that
\[
a_j \frac{dW}{\prod_{i\in B_j} \, (W-z_i)^{m_i}}, \hspace{5pt} \text{\rm where} a_j = \gamma \prod_{l\ne j} \, (y_j-y_l)^{-M_{B_l}},
\]
has residues $\e_{B_j}$, with $z_{o_j}=0$ but no condition fixing the scale. A configuration normalized by $z_{i'}=1$ for a second label $i'\in B_j$ has amplitude $a'$, and those with amplitude $a_j$ are obtained from it by $z\mapsto\rho z$ with $\rho^{w_j}=a_j/a'$. As $w_j<p$, this gives $w_j$ distinct solutions for each of the $n(\e_{B_j})$ normalized ones, that is, $\Psi(B_j)$ solutions with distinct coordinates. In total, the limit system has $(M-2)_{b-2}\prod_j\Psi(B_j)$ solutions in the region where Step~1 places the reductions.

\emph{Step 4: lifting.} The Jacobian matrix of the system at $\tau=0$ is block triangular because the equations for the blocks do not involve the $z_i$ there. Its Jacobian with respect to $(y_3,\dots,y_b,\gamma)$ is invertible by \Cref{prop:etale} for the pole orders $(M_{B_j})_j$. For the internal equations of $B_j$, \Cref{prop:etale} shows that, on configurations with $z_{o_j}=0$ and free scale, the kernel of the differential of $(z,a)\mapsto(\text{residues})$ is spanned by the infinitesimal scaling $(\dot z,\dot a)=(z,w_ja)$. Since $w_ja\ne0$, the kernel meets $\{\dot a=0\}$ only at $0$, so the square matrix of partial derivatives with respect to the $z_i$ is invertible. By the formal implicit function theorem, every solution of the limit system lifts to a unique solution over $k[[\tau]]$, which is also the only solution with this reduction over the valuation ring of any finite extension of $k((\tau))$. By Step~1, the lifts are exactly the configurations of type $\cP$.
\end{proof}

\begin{corollary}\label[corollary]{cor:recursion}
We have
\[
(M-2)_{N-2} = n_\mm(\e) + \sum_{\substack{\cP\text{ \rm adapted}\\|\cP| \geq 2}} (M-2)_{|\cP|-2} \prod_{B\in\cP} \, \Psi(B).
\]
\end{corollary}

\begin{proof}
By the nonresonant count, the generic fiber over $\bar{K}$ has $(M-2)_{N-2}$ affine-equivalence classes of strict configurations. We partition these classes according to their degeneration types. By \Cref{lem:normal-form}, the classes of singleton type are precisely those specializing to strict configurations with residues $\e$. By \Cref{prop:etale} and the implicit function theorem, each such configuration has exactly one lift. Thus the singleton type contributes $n_\mm(\e)$, while the nontrivial adapted types contribute the terms counted in \Cref{prop:branches}.
\end{proof}

We are ready to prove~\Cref{thm:A}.

\begin{proof}[Proof of \Cref{thm:A}]
The finiteness and reducedness of the strict configuration scheme were established after \Cref{prop:etale}. It remains to derive the counting formula.

Multiplying the identity of \Cref{cor:recursion} by $M-1$ and using
$(M-1)(M-2)_{j-2}=(M-1)_{j-1}$, we obtain
\begin{equation}\label{eq:recursion}
\Upsilon([N]) = \sum_{\cP\text{ \rm adapted}} (M-1)_{|\cP|-1} \prod_{B\in\cP} \, \Psi(B).
\end{equation}
The one-block partition contributes $\Psi([N]) = (M-1) n_\mm(\e)$. We prove by induction on $N$ that
\[
\Psi([N]) = \sum_{\cQ\text{ \rm adapted}} (1-M)^{|\cQ|-1}
\prod_{B\in\cQ} \, \Upsilon(B).
\]
Dividing this identity by $M-1$ gives \eqref{eq:mainM}, since
\[
\Upsilon(B) = (M_B-1)_{|B|-1} = \frac{(M_B-1)!}{(M_B-|B|)!}.
\]
For $N=2$, the assertion follows from \Cref{lem:two-poles}. Suppose now that $N \geq 3$ and that the formula holds for configurations with fewer than $N$ labeled poles. Separate the one-block term in \eqref{eq:recursion}:
\[
\Psi([N]) = \Upsilon([N]) - \sum_{\substack{\cP\text{ \rm adapted}\\|\cP| \geq 2}} (M-1)_{|\cP|-1} \prod_{A\in\cP} \, \Psi(A).
\]
Every block $A$ occurring in this sum is a proper subset of $[N]$. Since $\cP$ is adapted, its residue sum is zero, and its total pole order satisfies $M_A \leq M \leq p$. We may therefore apply the induction hypothesis to each factor $\Psi(A)$.

After substitution, a term is specified by an adapted partition $\cP$ of $[N]$ with at least two blocks, together with an adapted partition of each block of $\cP$. Equivalently, we may first choose the common
refinement $\cQ$, and then specify which blocks of $\cQ$ are grouped together to form the blocks of $\cP$.

Write $\cQ = \{B_1,\ldots,B_s\}$ and $a_i=M_{B_i}$. A grouping of these $s$ blocks is a partition $\cG$ of $[s]$. For $g\in\cG$, the union of the blocks $B_i$ with $i \in g$ has total pole order $a_g = \sum_{i\in g} \, a_i$. The corresponding contribution from the induction hypothesis is $(1-a_g)^{|g|-1} \prod_{i\in g} \, \Upsilon(B_i)$. Consequently, for a fixed $\cQ$, the coefficient of
$\prod_{B\in\cQ}\,\Upsilon(B)$ in the sum over nontrivial $\cP$ is
\[
\sum_{\substack{\cG\text{ \rm partition of }[s]\\|\cG| \geq 2}} (M-1)_{|\cG|-1} \prod_{g\in\cG} \, (1-a_g)^{|g|-1}.
\]
Here $\sum_i \, a_i=M$. By \Cref{lem:coarsening}, the same sum extended to all partitions $\cG$ equals $0$ when $s \geq 2$. The omitted one-block partition contributes $(1-M)^{s-1}$. Thus the displayed coefficient is $-(1-M)^{s-1}$.

It follows that
\[
\Psi([N]) = \Upsilon([N]) + \sum_{\substack{\cQ\text{ \rm adapted}\\|\cQ| \geq 2}} (1-M)^{|\cQ|-1} \prod_{B\in\cQ} \, \Upsilon(B),
\]
which is the required formula, since $\Upsilon([N])$ is precisely the contribution of the one-block partition. This completes the induction.

Finally, the formula gives the number of points of the finite reduced configuration scheme. Hence, for $M \geq 3$, a differential with the prescribed data and a single zero exists exactly when the right-hand side of \eqref{eq:mainM} is positive. The case $M=2$ is the two-pole counting convention already discussed.
\end{proof}

\Cref{cor:simple} covers Henrio's original setting. In \cite[\S3.5.2]{Henrio}, $m$ is prime to $p$, $\e \in(\F_p^\times)^{m+1}$, and the scheme is defined by the moments of degrees $1 \leq \nu \leq m-1$ that are prime to $p$; since $F_{p\nu} = F_\nu^p$ when $\e$ has entries in $\F_p$, it has the same points as the moment scheme with $h=m$, and for $m<p$ it is equal to that scheme.

\section{The collision diagonals}\label{sec:moment}

We now move from the finite strict locus to the projective scheme $X_\e$, which includes coincident poles. The chosen order of the forms $\Xi_q$ and the successive saturations determine a residual degree flag; we prove the proper-intersection assertions required for this flag. In \Cref{sec:moment,sec:block,sec:flag,sec:local,sec:proofs}, we use the notation: $M \leq p$ and $\e \in (k^\times)^N$ has sum zero. Recall that $T_1=0$, $\cR = k[T_2,\dots,T_N]$, and $\Xi_1,\dots,\Xi_{N-1} \in \cR$.

The following lemma is a Jacobian criterion for the generalized moment equations. It shows that, provided the associated differential does not vanish, the successive equations have linearly independent differentials. This will be used to control the local geometry of the moment scheme and to justify the regularity assertions required for the degree flag. Recall that, with the moment polynomials $F_\nu$, we have the formal primitive $\Lambda_T = \sum_{\nu =1}^{M-1} \, \left( F_\nu(T)/\nu \right) Z^{-\nu}$, the excess pole divisor $\tilde{Q}_T(Z) = \prod_{i=1}^N \, (Z-T_i)^{m_i-1}$, and the numerator of the canonical rational correction $R_T$ (the polynomial part of $\tilde{Q}_T\Lambda_T$) from \Cref{sec:higher}.

\begin{lemma}\label[lemma]{lem:jacobian}
Let $K \supseteq k$ be a field, $T\in K^N$ and $0 \leq j\leq N-2$ with $\Xi_1(T) = \dots = \Xi_j(T) = 0$, and put $\rho_i = e_i\tilde Q_T(T_i)-(m_i-1)R_T(T_i)$. Then
\[
\frac{\partial \Xi_q}{\partial T_i}(T) = \rho_i \, T_i^{\,q-1}, \hspace{3pt} 1\leq q\leq j+1, \ 1\leq i\leq N.
\]
If $\omega_T \neq 0$, then the differentials of $\Xi_1,\dots,\Xi_{j+1}$ at $T$ are linearly independent, also after restriction to the hyperplane on which $T_1$ is constant.
\end{lemma}

\begin{proof}
We first compute the derivatives of the generalized moment equations. Differentiating $\Lambda_T$ and $\tilde Q_T$, and expanding at infinity, give
\[
\frac{\partial\Lambda_T}{\partial T_i} = \frac{e_i}{Z-T_i} + O(Z^{-M}), \hspace{5pt} \text{\rm and} \frac{\partial\tilde Q_T}{\partial T_i} = -\frac{(m_i-1)\tilde Q_T}{Z-T_i}.
\]
Since $\deg \tilde{Q}_T=\delta = M-N$, the error term in the first identity, after multiplication by $\tilde Q_T$, contributes only powers $Z^{-N}$ and lower.

Now differentiate $\tilde Q_T\Lambda_T$ by the product rule. At the given configuration, the hypothesis $\Xi_1(T)=\cdots=\Xi_j(T)=0$
implies $\tilde Q_T\Lambda_T = R_T+O(Z^{-j-1})$. Thus, for $1 \leq q \leq j+1$, the coefficient of $Z^{-q}$ in the derivative is the same
as that in
\[
\frac{e_i\tilde Q_T(Z)-(m_i-1)R_T(Z)}{Z-T_i}.
\]
Indeed, replacing $\tilde Q_T\Lambda_T$ by $R_T$ in the product rule introduces an error of order $O(Z^{-j-2})$.

For any polynomial $H(Z)$, the polynomial part of $H(Z)/(Z-T_i)$ is
$(H(Z)-H(T_i))/(Z-T_i)$. Hence its coefficient of $Z^{-q}$ is $H(T_i)T_i^{q-1}$. Applying this observation to the preceding expression gives
\[
\frac{\partial\Xi_q}{\partial T_i}(T) = \bigl(e_i\tilde Q_T(T_i)
-(m_i-1)R_T(T_i)\bigr)T_i^{q-1} = \rho_iT_i^{q-1},
\]
as asserted.

We now assume that $\omega_T \neq 0$ and prove linear independence. Let $B$ range over the equivalence classes of $T$, denote their distinct values by $y_B$, and let $s$ be their number. By \Cref{lem:omega}~\ref{omega:3},
\[
\omega_T = \frac{P(Z)\,dZ} {\prod_B \, (Z-y_B)^{\delta_B+1}},
\]
for $\deg P\le s-j-2$. Since $P$ is nonzero, it can vanish at at most $s-j-2$ of the $s$ distinct values $y_B$. Consequently, there are at least $j+2$ classes $B$ for which $P(y_B)\neq 0$.

We show that each such class contains a label $i$ with $\rho_i \neq 0$. If $\delta_B=0$, every pole in $B$ is simple, and $\tilde Q_T(y_B)\neq 0$. Thus $\rho_i = e_i \tilde Q_T(y_B)\neq 0$ for $i\in B$, because all prescribed residues are nonzero. If $\delta_B>0$, the condition $P(y_B)\neq 0$ means that $\omega_T$ has a pole of order exactly $\delta_B+1$ at $y_B$. Its highest-order term must come from $df_T$, since the logarithmic part of $\omega_T$ has at most a simple pole. It follows that $f_T=R_T/\tilde Q_T$ has a pole of order $\delta_B$ at $y_B$, and in particular, $R_T(y_B) \neq 0$. Choose $i\in B$ with $m_i\geq 2$. Since $\tilde Q_T(y_B) = 0$, we obtain $\rho_i=-(m_i-1)R_T(y_B)\neq 0$. Here $m_i-1$ is nonzero in $K$, since $1\leq m_i-1 < M\leq p$. We have therefore found at least $j+2$ distinct values $T_i$ at which some $\rho_i$ is nonzero. At most one of these values belongs to the class containing the label $1$, so at least $j+1$ remain after fixing $T_1$.

Suppose that $\sum_{q=1}^{j+1} \, \varphi_q\,d\Xi_q=0$ on the hyperplane $dT_1=0$. By the derivative formula already proved,
for every $i\neq 1$ we have $\rho_i\sum_{q=1}^{j+1} \varphi_qT_i^{q-1}=0$. Thus the polynomial $\sum_{q=1}^{j+1}\varphi_q Z^{q-1}$ of degree at most $j$, vanishes at at least $j+1$ distinct points. It must therefore be identically zero. Hence all $\varphi_q$ vanish,
proving the required independence.
\end{proof}

Let $\Ad_b(\e)$ denote the set of adapted partitions of $[N]$ with $b$ blocks. Since the $e_i$ are nonzero, every adapted subset has at least two elements. For a partition $\cP$ of $[N]$ with at least two blocks, the \emph{collision diagonal} $\Delta_\cP\subseteq\PP^{N-2}$ is the linear subspace where $T_i=T_j$ whenever $i$ and $j$ lie in the same block. It has dimension $|\cP|-2$ and degree one, and distinct partitions yield distinct diagonals.

\begin{proposition}\label[proposition]{prop:diagonals}
Under the above notation, the following statements hold.
\begin{enumerate}[label=(\alph*)]
\item\label{diag:1} The complement of $U_\e$ in $X_\e$ is the union of the diagonals $\Delta_\cP$ of the adapted partitions $\cP$ with at least two blocks, and all $\Xi_q$ with $q\leq N-1$ vanish on it.
\item\label{diag:2} $U_\e$ is open and closed in $X_\e$, and the ideal $(\Xi_1,\dots,\Xi_{N-2}):\Xi_{N-1}^\infty$ defines $U_\e$.
\end{enumerate}
\end{proposition}

\begin{proof}
If $\cP$ is adapted, then the equality partition of a point of $\Delta_\cP$ is coarser than $\cP$, hence adapted, and all $\Xi_q$ vanish there by \Cref{lem:omega}~\ref{omega:3}. Conversely, a point of $X_\e$ that is not strict has at most $N-1$ distinct coordinates, so its equality partition is adapted by~\eqref{eq:collision}; it has at least two blocks because the point has $T\ne0=T_1$. This proves~\ref{diag:1}. By~\eqref{eq:strict}, $U_\e$ is finite, hence closed. By~\eqref{eq:amplitude} and~\ref{diag:1}, $U_\e = X_\e \cap D_+(\Xi_{N-1})$, so the last assertion follows from \Cref{lem:saturation}~\ref{sat:1}.
\end{proof}

While $U_\e$ is finite, the diagonal of an adapted partition with $b\ge3$ blocks has positive dimension. This is the excess that the degree flag has to handle.

\section{Local equations along collision diagonals}\label{sec:block}
In this section, we study the moment equations near a collision diagonal corresponding to an adapted partition. Using coordinates that separate the centers of the blocks from their internal displacements, we show that the global moment equations are locally equivalent to the internal equations of the individual blocks. This description will be used to identify the collision components and compute their multiplicities.

Fix an adapted partition $\cP = \{B_1,\dots,B_b\}$ of $[N]$ with $b \geq 2$, numbered so that $1 \in B_1$, and choose in each block an \emph{anchor} $o_j\in B_j$, with $o_1=1$. Set $w_j=w_{B_j}$, $\delta_j=\delta_{B_j}$, and $r_j=|B_j|-1=w_j-\delta_j$. Also let $r=r_1+\dots+r_b=N-b$.  On $\PP^{N-2}$, we use the linear coordinates $y_j=T_{o_j}$ for $2\leq j\leq b$, and $u_i=T_i-y_{j(i)}$ for $i\notin\{o_1,\dots,o_b\}$, where $B_{j(i)}$ is the block containing $i$, $y_1=0$, and $u_{o_j}=0$. These are $(b-1)+r=N-1$ coordinates, so $\cR=k[y_2,\dots,y_b,u]$, and $\Delta_\cP=V(u)$. We call $y_j$ the \emph{center} of $B_j$ and the $u_i$ its \emph{displacements}.

For $\ell \geq 1$ with $\delta_j+\ell\leq M-1$ we write $\Xi^j_\ell$ for the form $\Xi_\ell$ of \eqref{eq:Xi} attached to the label set $B_j$, with its pole orders and residues, and evaluated at the displacements of $B_j$; it has degree $\delta_j+\ell$. For $\ell>r_j$ we use \eqref{eq:Xi} as the definition. The \emph{internal equations} of $B_j$ are $\Xi^j_1,\dots,\Xi^j_{r_j}$, the last of which has degree $w_j$, and $J_\cP\subseteq\cR$ is the ideal generated by the internal equations of all blocks. For simple poles, they are the moments of the block, up to constants. Put also $\tilde Q_j(\zeta)=\prod_{i\in B_j} \, (\zeta-u_i)^{m_i-1}$, and define the \emph{block differential} of $B_j$ as $\omega^j=\sum_{i\in B_j} \, e_i \, d\zeta/(\zeta-u_i)$ in the coordinate $\zeta=Z-y_j$.

\begin{lemma}\label[lemma]{lem:block-exact}
Let $E$ be a $k$-algebra and consider displacements with values in $E$. Then $\Xi^j_1=\dots=\Xi^j_{r_j}=0$ if and only if $\omega^j=-df$ for some $f=R/\tilde Q_j$ with $\deg R<\delta_j$, and then $\Xi^j_\ell=0$ for every $\ell$ with $\delta_j+\ell\le M-1$. Consequently, each such $\Xi^j_\ell$ with $\ell>r_j$ is a combination of $\Xi^j_1,\dots,\Xi^j_{r_j}$ whose coefficients are homogeneous of positive degree in the displacements of $B_j$.
\end{lemma}

\begin{proof}
The first assertion is \Cref{lem:omega}~\ref{omega:2} for the label set $B_j$ with $|B_j|-1$ in place of $j$, together with its converse. If $\omega^j=-df$ with $f=\sum_\nu f_\nu\zeta^{-\nu}$, then $f_\nu=F_\nu/\nu$ for $\nu\le M-1$, where $F_\nu$ is the moment of the block, and the coefficient of $\zeta^{-\ell}$ in the polynomial $f\tilde Q_j$ is $\Xi^j_\ell=0$. Applying this over $E=k[u]/(\Xi^j_1,\dots,\Xi^j_{r_j})$ shows that $\Xi^j_\ell$ lies in this homogeneous ideal; it has degree higher than the generators.
\end{proof}

So $V(J_\cP)$ is the locus where every block differential is exact. The next proposition expresses the global equations in terms of the internal ones.

\begin{proposition}\label[proposition]{prop:expansion}
For $1 \leq q \leq N-1$ there are $\theta_{q,(j,\ell)}\in\cR$, $1\leq j \leq b$, $1 \leq\ell \leq r_j$, with
\begin{equation}\label{eq:expansion}
\Xi_q = \sum_{j=1}^b \, \sum_{\ell=1}^{r_j} \, \theta_{q,(j,\ell)}\,\Xi^j_\ell,
\end{equation}
where
\[
\theta_{q,(j,\ell)} \equiv \Res_{y_j}\frac{Z^{q-1}G_j(Z)\,dZ}{(Z-y_j)^\ell} \pmod{(u)} \text{ \rm and }  G_j=\prod_{i\ne j}(Z-y_i)^{\delta_i}.
\]
In particular, $\Xi_q\in J_\cP$ for all $q\le N-1$.
\end{proposition}

\begin{proof}
The main observation is that the formal primitive $\Lambda_T$ can be decomposed according to the blocks of $\cP$. Write $\zeta_j = Z-y_j$ and consider the truncated formal primitive associated with $B_j$:
\[
\Lambda_j = \sum_{\nu=1}^{M-1} \frac{\sum_{i\in B_j}e_i u_i^\nu}{\nu}
\zeta_j^{-\nu}.
\]
We use the same truncation order $M-1$ as for $\Lambda_T$. Since $\cP$ is adapted, the residues in each block sum to zero, and therefore
\[
\sum_{i\in B_j}\frac{e_i\,dZ}{Z-T_i} = -d\Lambda_j+O(Z^{-M-1})\,dZ.
\]
Summing over the blocks gives the corresponding expansion of the global logarithmic differential. Both $\Lambda_T$ and $\sum_j \, \Lambda_j$ have zero constant term at infinity. Since the integers
$1, \dots, M-1$ are invertible, comparison of their derivatives gives
$\Lambda_T = \sum_{j=1}^b \, \Lambda_j+O(Z^{-M})$. Now $\tilde Q_T = \prod_j \, \tilde Q_j(\zeta_j)$ has degree $\delta=M-N$. Multiplying the preceding identity by $\tilde Q_T$ yields
\[
\tilde Q_T\Lambda_T = \sum_{j=1}^b \, \left(\prod_{h \neq j} \, \tilde Q_h(\zeta_h)\right) \tilde Q_j(\zeta_j)\Lambda_j+O(Z^{-N}).
\]
Thus the coefficients of $Z^{-1},\dots,Z^{-(N-1)}$ on the two sides agree.

For each block, the negative-power coefficients of $\tilde Q_j(\zeta_j) \Lambda_j$ are precisely the internal equations $\Xi^j_\ell$, in the range needed below. Its polynomial part makes no
contribution to the negative powers after multiplication by the other factors, which are polynomials. More precisely, the product $\prod_{h\neq j} \tilde Q_h(\zeta_h)$ has degree $\delta-\delta_j$. Hence its product with $\zeta_j^{-\ell}$ can contribute to the coefficient of $Z^{-q}$ only when
$\ell \leq q+\delta-\delta_j$. We therefore obtain
\[
\Xi_q = \sum_{j=1}^b \, \sum_{\ell=1}^{q+\delta-\delta_j} \,
\left[Z^{-q}\right] \frac{\prod_{h\neq j} \, \tilde Q_h(\zeta_h)}{(Z-y_j)^\ell}
\,\Xi^j_\ell.
\]
All the coefficients in this expression are polynomials in the centers and displacements. Moreover, $\delta_j+\ell\le\delta+q\le M-1$, so every internal equation appearing here is defined in the required range. Some terms may involve $\Xi^j_\ell$ with $\ell>r_j$. By \Cref{lem:block-exact}, each such equation is a combination of
$\Xi^j_1,\dots,\Xi^j_{r_j}$, with coefficients of positive degree in the displacements of $B_j$. Substituting these expressions gives
the first identity in \eqref{eq:expansion}. In particular, every global equation $\Xi_q$ belongs to $J_\cP$.

It remains to identify the coefficients $\theta_{q,(j,\ell)}$ along the diagonal. The substitutions just made do not change these coefficients modulo $(u)$, since their additional terms vanish when $u=0$. At $u=0$ we have $\tilde Q_h(Z-y_h)=(Z-y_h)^{\delta_h}$, and therefore $\prod_{h\neq j} \, \tilde Q_h(Z-y_h)=G_j(Z)$. Consequently,
\[
\theta_{q,(j,\ell)} \equiv \left[Z^{-q}\right] \frac{G_j(Z)}{(Z-y_j)^\ell} \pmod{(u)}.
\]
Finally, the rational function on the right has no finite pole other than $y_j$. By the residue theorem, its coefficient
of $Z^{-q}$ is $\Res_{y_j}\frac{Z^{q-1}G_j(Z)\,dZ}{(Z-y_j)^\ell}$. This proves the second identity in \eqref{eq:expansion}.
\end{proof}

Let $\Theta=(\theta_{q,(j,\ell)})$ be the square matrix formed by the rows $1\le q\le r$ of \eqref{eq:expansion}.

\begin{theorem}\label[theorem]{thm:block}
At every point of $\Delta_\cP$ where the centers $y_1,\dots,y_b$ are distinct, in particular at the generic point of $\Delta_\cP$, the matrix $\Theta$ is invertible, and in the local ring there
\[
(\Xi_1,\dots,\Xi_r)=(\Xi_1,\dots,\Xi_{N-1})=J_\cP .
\]
Moreover, if $(a_{j,\ell})$ is the last column of $\Theta^{-1}$, then at $u=0$
\begin{equation}\label{eq:kappa}
a_{j,r_j}=\kappa_j  \coloneqq \prod_{i\neq j} \, (y_j-y_i)^{-w_i} \hspace{5pt}\text{\rm for } 1\leq j \leq b.
\end{equation}
\end{theorem}

\begin{proof}
Work at $u=0$ over a field with distinct centers. A row combination of $\Theta$ with coefficients $\varphi_1, \dots, \varphi_r$ corresponds to $\varphi= \sum_q \, \varphi_q z^ {q-1}$, with $\deg \varphi < r$. By~\eqref{eq:expansion}, its $(j,\ell)$-entry is $\Res_{y_j} \varphi G_j\,dZ/(Z-y_j)^\ell$, the coefficient of $(Z-y_j)^{\ell-1}$ in $\varphi G_j$ at $y_j$. If all entries vanish, $(Z-y_j)^{r_j}$ divides $\varphi G_j$, and hence $\varphi$, since $G_j(y_j) \neq 0$. A nonzero polynomial of degree less than $r$ cannot vanish to total order $r$ at distinct centers. Thus the specialized determinant is nonzero, so it is a unit in the local ring where centers remain distinct. Therefore $\Theta$ is invertible there, and $\Xi^j_\ell\in (\Xi_1, \dots, \Xi_r)$ for $\ell \leq r_j$. Together with $\Xi_q \in J_\cP$, this gives the equalities.

Since $\Theta\,(a_{j,\ell})$ is the last unit vector, pairing the entries of $\varphi$ with $(a_{j,\ell})$ gives $\varphi_r$. Take $\varphi=(Z-y_j)^{r_j-1}\prod_{i\ne j}(Z-y_i)^{r_i}$, which is monic of degree $r-1$. Its entries at the blocks $i\ne j$ vanish, and so do those at $(j,\ell)$ with $\ell<r_j$. The entry at $(j,r_j)$ is the value at $y_j$ of $\varphi G_j/(Z-y_j)^{r_j-1}$, namely $\prod_{i\ne j}(y_j-y_i)^{r_i+\delta_i}=\kappa_j^{-1}$. So $a_{j,r_j}\kappa_j^{-1}=1$.
\end{proof}

So near a point of $\Delta_\cP$ with distinct centers, $X_\e$ coincides with $V(J_\cP)$, and the first $r\le N-2$ equations already define it. The blocks need not be minimal, and in that case $V(J_\cP)$ can be larger than $\Delta_\cP$. Over $\C$ and for simple poles, the invertibility of $\Theta$ is the confluent Vandermonde computation in \cite[Lem.~7.8]{Sugiyama1}.

\section{Residual intersections and the degree flag}\label{sec:flag}

We now impose the moment equations successively, removing at each stage the components on which the next equation vanishes identically. This gives a degree flag whose final term is the strict configuration scheme. We prove that the successive intersections have the expected
dimensions and express the number of strict configurations in terms of the degrees discarded along the way.

Recall the ideals $C_j$ and $D_j$ of $\cR$ from \eqref{eq:flag}, with $C_0=(0)$. These ideals are homogeneous. Let $d_j=\deg_{N-2-j}C_j$ for $0\le j\le N-2$, so that $d_0=1$, and let $\beta_j=\deg_{N-2-j}D_j-d_j$ denote the degree discarded at step $j$. The next proposition shows that these degrees are well-defined.

\begin{proposition}\label[proposition]{prop:flag}
Let $1\leq j\leq N-2$. The following hold.
\begin{enumerate}[label=(\alph*)]
\item\label{flag:1} We have $C_j=(\Xi_1,\dots,\Xi_j):\Xi_{j+1}^\infty$.
\item\label{flag:2} The ideal $C_j$ is radical, and $V(C_j) \subseteq \PP^{N-2}$ is empty or of pure dimension $N-2-j$.
\item\label{flag:3} The element $\Xi_j$ is nonzerodivisor on $\cR/C_{j-1}$, $V(D_j)$ is empty or of pure dimension $N-2-j$, and $\deg_{N-2-j} D_j=(\delta+j) \, d_{j-1}$.
\item\label{flag:4} We have $d_{N-2}=n_\mm(\e)$, and
\begin{equation}\label{eq:flag-sum}
n_\mm(\e)=\frac{(M-2)!}{(M-N)!}-\sum_{j=1}^{N-2}\frac{(M-2)!}{(M-N+j)!}\,\beta_j .
\end{equation}
\end{enumerate}
\end{proposition}

We work on the affine cone $\A^{N-1} = \Spec\cR$ over the ambient
projective space $\PP^{N-2}$, with coordinates $T_2,\dots,T_N$ and $T_1=0$. For a point $x=(x_2,\dots,x_N)$ in this affine space, set $x_1=0$ and denote by $\omega_x$ the differential $\omega_T$ defined in \Cref{sec:higher}, evaluated at $T=x$. This notation allows coincident coordinates.

\begin{proof}[Proof of \Cref{prop:flag}]
We first establish a local observation. Let $x$ be a point of the affine cone such that $\Xi_1(x)=\cdots=\Xi_j(x)=0$ and $\omega_x \neq 0$. Then, for every $0\leq i\leq j$, $\cR_x/(\Xi_1,\dots,\Xi_i)$ is a regular local ring of dimension $\dim\cR_x-i$. Moreover,
\begin{equation}\label{eq:local-flag}
(D_j)_x=(\Xi_1,\dots,\Xi_j)_x.
\end{equation}

The first claim holds because the differentials of $\Xi_1,\dots,\Xi_j$ at $x$ are independent by \Cref{lem:jacobian}. In particular, for $i<j$ the element $\Xi_{i+1}$ is nonzero in the domain $\cR_x/(\Xi_1,\dots,\Xi_i)$. Saturation commutes with localization, so $(C_i)_x=(\Xi_1,\dots,\Xi_i)_x$ for $i<j$ by induction: if this holds for $i-1$, then $(D_i)_x=(\Xi_1,\dots,\Xi_i)_x$, and saturating by the nonzerodivisor $\Xi_{i+1}$ changes nothing. The case $i=j-1$ gives $(D_j)_x$.

Let $x$ now be any point with $\Xi_{j+1}(x)\neq0$. If $\Xi_1,\dots,\Xi_j$ vanish at $x$, then $\omega_x \neq 0$ by \Cref{lem:omega}~\ref{omega:2}, because $\delta+j+1\le M-1$ is invertible, and \eqref{eq:local-flag} applies. Otherwise, $(\Xi_1,\dots,\Xi_j)_x$ and the larger ideal $(D_j)_x$ are both the unit ideal. So $D_j$ and $(\Xi_1,\dots,\Xi_j)$ agree after inverting $\Xi_{j+1}$, and~\ref{flag:1} follows from \Cref{lem:saturation}~\ref{sat:3}. Moreover, the ring $(\cR/D_j)_{\Xi_{j+1}}$ is regular of dimension $N-1-j$ at each closed point, so~\ref{flag:2} follows from \Cref{lem:saturation}~\ref{sat:1},~\ref{sat:2}.

For $j \geq 2$, the first claim of~\ref{flag:3} is \Cref{lem:saturation}~\ref{sat:1} for $C_{j-1}$. For $j=1$, we need $\Xi_1 \neq 0$. At a point $x$ with distinct coordinates $\omega_x \neq 0$ by~\Cref{lem:omega}~\ref{omega:3}, so $d \Xi_1 \neq 0$ at $x$ by~\Cref{lem:jacobian} with $j=0$. The rest of~\ref{flag:3} follows from~\ref{flag:2} for $C_{j-1}$, Krull's principal ideal theorem, and \eqref{eq:nzd-degree}. For~\ref{flag:4}, $C_{N-2}$ defines $U_\e$ by~\ref{flag:1} and \Cref{prop:diagonals}~\ref{flag:2}, so $d_{N-2}=n_\mm(\e)$ by~\eqref{eq:strict}. By~\ref{flag:3}, $d_j=(\delta+j)\,d_{j-1}-\beta_j$; dividing by $(\delta+j)!$ and summing over $j$ gives~\eqref{eq:flag-sum}.
\end{proof}

By~\eqref{eq:degree-cycle}, $\beta_j$, the discarded degree at the $j^{\text \rm th}$ step, equals the sum of $\length((\cR/D_j)_{\p_Z}) \deg Z$ over the components $Z$ of $V(D_j)$ where $\Xi_{j+1}$ vanishes identically. Indeed, at the generic point of any other component, $\Xi_{j+1}$ is a unit and the saturation changes nothing, whereas at the generic point of such a $Z$ the local ring of $\cR/D_j$ is Artinian, $\Xi_{j+1}$ is nilpotent there, and the saturation becomes the unit ideal. We call these $Z$ the components \emph{discarded} at step $j$, and the length the multiplicity of $Z$. It remains to identify them.

\begin{proposition}\label[proposition]{prop:removed}
Let $1 \leq r \leq N-2$. Every component discarded at step $r$ is a diagonal $\Delta_\cP$ with $\cP \in \Ad_{N-r}(\e)$. Conversely, if $\cP \in \Ad_{N-r}(\e)$ and $\Delta_\cP \subseteq V(D_r)$, then $\Delta_\cP$ is a component discarded at step $r$.
\end{proposition}

\begin{proof}
Put $b=N-r$, let $Z$ be a component discarded at step $r$, let $x$ be the generic point of the affine cone over $Z$, and let $\cQ$ be the equality partition of $x$, with $b'$ blocks. Then $Z\subseteq \Delta_\cQ$, and $\Xi_1,\dots,\Xi_{r+1}$ vanish at $x$, because $D_r \supseteq (\Xi_1,\dots,\Xi_r)$.

Suppose that $\omega_x \neq 0$. By \Cref{lem:jacobian} with $j=r$, the differentials of $\Xi_1,\dots,\Xi_{r+1}$ at $x$ are linearly independent, so $\Xi_{r+1}$ is nonzero in the regular local ring $\cR_x/(\Xi_1,\dots,\Xi_r)$. By~\eqref{eq:local-flag}, this ring is $(\cR/D_r)_x$. It is Artinian because $Z$ is a component of $V(D_r)$, so it is the residue field at $x$, where $\Xi_{r+1}$ vanishes, a contradiction.

So $\omega_x=0$, and $\cQ$ is adapted by \Cref{lem:omega}~\ref{omega:3}. By \Cref{prop:flag}~\ref{flag:3}, $b-2 = \dim \, Z \leq \dim \, \Delta_\cQ = b'-2$. If $b'>b$, put $r'=N-b'<r$. The point $x$ lies over a point of $\Delta_\cQ$ with distinct centers, so \Cref{thm:block}, applied to $\cQ$, gives $\Xi_r\in(\Xi_1,\dots,\Xi_{r'})_x\subseteq(\Xi_1,\dots,\Xi_{r-1})_x$, and then $(C_{r-1})_x$ is the unit ideal by \Cref{prop:flag}~\ref{flag:1}. This is impossible, as $Z \subseteq V(D_r) \subseteq V(C_{r-1})$. Hence $b'=b$ and $Z = \Delta_\cQ$.

Conversely, if $\Delta_\cP\subseteq V(D_r)$, then $\Delta_\cP$ is a component because $V(D_r)$ has pure dimension $b-2$, and $\Xi_{r+1}$ vanishes on it by \Cref{prop:diagonals}~\ref{diag:1}.
\end{proof}

\section{Local multiplicities of collision diagonals}\label{sec:local}

In this section, we compute the multiplicities of the collision diagonals that contribute to the degree flag. For a fixed adapted partition, we study the retained local scheme at the generic point of its diagonal. A tame rescaling separates the collisions into independent systems on the individual blocks, allowing us to express the multiplicity as a product of their configuration counts.

Fix an adapted partition $\cP=\{B_1, \dots, B_b\}$ with $b \geq 2$ and use the block coordinates and notation of \Cref{sec:block}; in particular, $r=N-b$ and $2\leq b\leq r\leq N-2$ because each block has at least two elements. Dehomogenize by $y_2=1$ and let $K=k(y_3, \dots, y_b)$ be the function field of $\Delta_\cP$ (with $K=k$ if $b=2$). The local ring of $\PP^{N-2}$ at the generic point $\eta$ of $\Delta_\cP$ is $K[u]_{(u)}$, with completion $K[[u]]$. We define the \emph{retained germ} of $\cP$ by
\[
A_\cP=K[[u]]\big/\big((\Xi_1,\dots,\Xi_{r-1}):\Xi_r^\infty\big),
\]
and the \emph{multiplicity} by
\[
m_\cP=\length(A_\cP/\Xi_rA_\cP).
\]
Since completion is flat, by \Cref{prop:flag}~\ref{flag:1} and \Cref{lem:saturation}~\ref{sat:4}, the ring $A_\cP$ is the completion of the local ring of $\cR/C_{r-1}$ at $\eta$, and $A_\cP/\Xi_rA_\cP$ is the completion of the local ring of $\cR/D_r$ there. Hence
\begin{equation}\label{eq:m-length}
m_\cP= \length\big((\cR/D_r)_{\p_\eta}\big),
\end{equation}
and $m_\cP=0$ if and only if $\Delta_\cP \not\subseteq V(D_r)$, if and only if $A_\cP=0$; note that $\Xi_r$ vanishes on $\Delta_\cP$.

\begin{lemma}\label[lemma]{lem:retained}
Under the above notation, if $A_\cP \neq 0$, then $A_\cP$ is reduced and one-dimensional, and $t \mapsto \Xi_r$ makes $A_\cP$ a free $K[[t]]$-module of rank $m_\cP$.
\end{lemma}

\begin{proof}
Under the hypothesis $A_\cP \neq e0$, the generic point of $\Delta_\cP$ lies in $V(C_{r-1})$, which is reduced and of pure dimension $N-1-r=b-1$ by \Cref{prop:flag}~\ref{flag:2}, while $\dim \, \Delta_\cP = b-2$. Thus, the local ring of $\cR/C_{r-1}$ at $\eta$ is reduced and one-dimensional, and so is its completion. By \Cref{prop:flag}~\ref{flag:3} and flatness, $\Xi_r$ is a nonzerodivisor on $A_\cP$ and lies in the maximal ideal. Now apply \Cref{lem:finite-free}.
\end{proof}

By~\Cref{thm:block}, the matrix $\Theta$ is invertible over $K[u]_{(u)}$. Let $a_{j,\ell}\in K[[u]]$ be the entries of the last column of $\Theta^{-1}$. Then for every $K[[u]]$-algebra $E$ and $t\in E$ we have:
\begin{equation}\label{eq:graph}
\Xi_1= \dots= \Xi_{r-1}=0, \ \Xi_r=t\ \text{in }E \iff \Xi^j_\ell= a_{j,\ell}(u)\,t\ \text{in }E \ \text{\rm for all } 1\leq j\leq b, \ 1 \leq \ell \leq r_j,
\end{equation}
and $a_{j,r_j}(0) = \kappa_j \in K^\times$ by~\eqref{eq:kappa}.

The next lemma shows that a branch that reaches the diagonal has exactly one scale in each block. Its proof applies the cluster residue estimate to the differential associated with that block.

\begin{lemma}\label[lemma]{lem:weights}
Let $\cO \supseteq K$ be a complete discrete valuation ring with valuation $v$ and uniformizer $\pi$. Let $u \in \cO^r$ with $v(u_i)>0$ for all $i$, and let $0 \neq t \in\cO$ satisfy $\Xi^j_\ell(u)=a_{j,\ell}(u)t$ for all $j,\ell$. Fix $j$ and set $\alpha=\min_{i\in B_j}v(u_i)$. Then $v(t)=w_j\alpha$. Moreover, the reduction $\bar z$ of $z=(u_i/\pi^{\alpha})_{i\in B_j}$ has distinct coordinates and satisfies $\Xi^j_\ell(\bar z)=0$ for $1\le\ell<r_j$ and $\Xi^j_{r_j}(\bar z)\ne0$.
\end{lemma}

\begin{proof}
Fix a block $B=B_j$ and set $\alpha = \min_{i\in B} \, v(u_i)$. Since $a_{j,r_j}(u)$ reduces to $\kappa_j \neq 0$, the last equation in~\eqref{eq:graph} gives $\Xi^j_{r_j}(u)=a_{j,r_j}(u)t \neq 0$. Thus not all displacements in $B$ vanish, and $0 < \alpha < \infty$.

We first determine $\alpha$ by examining the differential associated with this block. By \Cref{lem:omega}~\ref{omega:1}, it can be written as
\[
\omega= \frac{P(W)\,dW}{\prod_{i\in B}(W-u_i)^{m_i}}, \hspace{5pt} \text{\rm where } P(W)=\sum_{\ell=1}^{r_j} p_\ell W^{r_j-\ell}.
\]
Each coefficient $p_\ell$ is a linear combination of $\Xi^j_1(u), \dots, \Xi^j_\ell(u)$. The coefficient of $\Xi^j_\ell(u)$ is
$\delta_j+\ell$, while the coefficients of the earlier equations are homogeneous polynomials of positive degree in $u$.

Since $\Xi^j_\ell(u)=a_{j,\ell}(u)t$ and all the displacements lie in the maximal ideal, we obtain $p_\ell/t\in\cO$ for $1\le\ell\le r_j$, and, for the constant coefficient of $P$, $\frac{p_{r_j}}{t}
\equiv w_j\kappa_j\pmod{\m}$. This is a unit because $w_j<p$ and
$\kappa_j \neq 0$.

Now rescale the block by writing $W=\pi^\alpha V$, and $z_i = u_i/\pi^\alpha$. The differential becomes
\[
\omega=
\frac{a\,G(V)\,dV}
{\prod_{i\in B}(V-z_i)^{m_i}}, \hspace{5pt} \text{\rm with } a=t\pi^{-\alpha w_j},
\]
where
$G(V) = \sum_{\ell=1}^{r_j} \, \pi^{\alpha(r_j-\ell)} \frac{p_\ell}{t}V^{r_j-\ell}$. The preceding calculation shows that $G\in\cO[V]$ and $\overline G= w_j\kappa_j\neq 0$.

By the choice of $\alpha$, all $z_i$ are integral, and at least two have distinct reductions: the anchor has coordinate $0$, while some displacement has valuation exactly $\alpha$. If some $z_i$ coincide, we group the corresponding labels and add their pole orders. Thus \Cref{lem:cluster} applies to the rescaled differential.

Its residues are sums of the prescribed residues $e_i$, and therefore belong to $K\subseteq\cO$. The cluster lemma gives $a  \in\cO$ and, for every cluster $C$ of the reductions, $e_C=a\,h_C$,
where $h_C\in \cO$ is a unit for at least one cluster. In fact, $a$ must be a unit. Otherwise, for a cluster with $h_C$ a unit, we would have $e_C\in\m$. Since $e_C\in K$, this would imply $e_C=0$, and hence $a h_C=0$, contrary to $a \neq 0$. Therefore $v(a)=0$. By the definition of $a$, this proves $v(t)=w_j\alpha$.

It remains to study the reduced configuration. By homogeneity of the
internal moment equations,
$\Xi^j_\ell(z)= \pi^{-\alpha(\delta_j+\ell)} a_{j,\ell}(u)t$. Since $w_j=\delta_j+r_j$, the valuation of the right-hand side is at least
$(r_j-\ell)\alpha$, and is exactly zero when $\ell=r_j$, because
$a_{j,r_j}(u)$ is a unit. Consequently, $\Xi^j_\ell(\bar z)=0$ for all $1\le\ell<r_j$, and $\Xi^j_{r_j}(\bar z)\neq 0$.

Finally, suppose that two coordinates of $\bar z$ coincide. The configuration then has at most $r_j$ distinct coordinates. Since its first $r_j-1$ internal moment equations vanish, \eqref{eq:collision}, applied to the label set $B$, shows that its equality partition is adapted. But then \Cref{lem:omega}~\ref{omega:3} implies that all its internal moment equations vanish, contradicting $\Xi^j_{r_j}(\bar z)\neq 0$. Hence the coordinates of $\bar z$ are pairwise distinct, as required.
\end{proof}

The valuation equality suggests the same tame rescaling as in \Cref{prop:branches}; the different weights $w_j$ are accommodated by a common base change. Let $\lambda=\operatorname{lcm}(w_1,\dots,w_b)$ and $\lambda_j=\lambda/w_j$; again $p\nmid\lambda$. Introduce $\tau$ with $\tau^\lambda=t$, and define \emph{divided coordinates} $z_i$ by $u_i=\tau^{\lambda_j}z_i$ for $i\in B_j$. Dividing the right-hand system of \eqref{eq:graph} by $\tau^{\lambda_j(\delta_j+\ell)}$ turns it into
\begin{equation}\label{eq:divided}
H_{j,\ell}(\tau,z) \coloneqq \Xi^j_\ell(z)-\tau^{\lambda_j(r_j-\ell)}\,a_{j,\ell}\big((\tau^{\lambda_{j(i)}}z_i)_i\big) = 0 \hspace{5pt}\text{\rm for } 1\leq j\leq b, 1\leq \ell \leq r_j,
\end{equation}
because $\lambda-\lambda_j(\delta_j+\ell)=\lambda_j(w_j-\delta_j-\ell)=\lambda_j(r_j-\ell)$. At $\tau=0$ we obtain the system
\begin{equation}\label{eq:divided-fiber}
\Xi^j_\ell(z)=0, \ \ 1\leq \ell <r_j, \hspace{5pt}\text{\rm and } \Xi^j_{r_j}(z)=\kappa_j, \ \ 1\leq j\leq b),
\end{equation}
which defines the \emph{divided fiber} $Y_\cP \subseteq \A^r_K$. It is the product of the schemes $Y_j \subseteq \A^{r_j}_K$ defined by the equations of the block $B_j$.

\begin{proposition}\label[proposition]{prop:divided}
Each $Y_j$ is finite \'{e}tale over $K$ of degree $\Psi(B_j) = w_j \, n(\e_{B_j})$. Hence $Y_\cP$ is finite \'{e}tale over $K$ of degree $\prod_j \, \Psi(B_j)$.
\end{proposition}

\begin{proof}
Fix $B=B_j$. As shown at the end of the proof of \Cref{lem:weights}, the equations defining $Y_j$ force all coordinates $z_i$ to be distinct. By \Cref{prop:moment-form}, these equations therefore
describe strict configurations with residues $\e_B$ and fixed amplitude $c=w_j\kappa_j$.

Choose a second label in $B$ and normalize its coordinate to $1$, keeping the anchor at $0$. Let $x$ denote a normalized configuration, with amplitude $c_x$. Every configuration with anchor
at $0$ is obtained uniquely by scaling the coordinates of $x$ by some $\rho\in\mathbb{G}_m$. Under this scaling, the amplitude becomes
$\rho^{w_j}c_x$.

Thus $Y_j$ is the fiber over $(\e_B,w_j\kappa_j)$ of the map
\[
(x,\rho) \longmapsto \bigl(\Res(x),\rho^{w_j}c_x\bigr).
\]
This map is \'{e}tale: the residue map is \'{e}tale by \Cref{prop:etale}, and the derivative with respect to $\rho$ is
$w_j\rho^{w_j-1}c_x$, which is nonzero because $w_j<p$.

Over $\bar K$ there are $n(\e_B)$ choices of the normalized configuration $x$. For each choice, the equation $\rho^{w_j}c_x=w_j\kappa_j$ has exactly $w_j$ distinct solutions.
Hence $Y_j$ is finite \'{e}tale over $K$ of degree $w_j n(\e_B) = \Psi(B)$.

Finally, $Y_\cP=\prod_jY_j$ is finite \'{e}tale over $K$, with degree
$\prod_j\, Psi(B_j)$.
\end{proof}

We now compute the local multiplicity of an adapted collision diagonal. The main step is to establish a bijection between the branches of the retained local scheme and the points of the divided fiber. The valuation analysis ensures that every branch has a limit in this fiber, while its \'{e}taleness gives a unique lift of each limiting point.

\begin{theorem}\label[theorem]{thm:local}
Let $\cP$ be an adapted partition with at least two blocks. Then
\[
m_\cP = \prod_{B\in\cP} \, \Psi(B)= \prod_{B\in\cP} \, (M_B-1) \,n(\e_B).
\]
\end{theorem}

\begin{proof}
We compare the rank of the retained germ with the number of points of the divided fiber. Choose a finite separable extension $K'/K$ over which $Y_\cP$ splits, and put $A'=A_\cP\otimes_K K'$, $\tilde A=A'[\tau]/(\tau^\lambda-\Xi_r)$. By \Cref{lem:retained}, if $A_\cP \neq 0$, then $\tilde A$ is free over $K'[[\tau]]$ of rank $m_\cP$. Moreover, its generic fiber $\tilde A[1/\tau]$ is reduced: this follows from the reducedness of $A_\cP$ and the separability of the base change. Thus the generic fiber is a product of fields.

We claim that these fields are all $K'((\tau))$, one for each point of $Y_\cP(K')$.

First, let $\xi\in Y_\cP(K')$. Since $Y_\cP$ is finite \'{e}tale, the Jacobian of the divided equations \eqref{eq:divided} with respect to $z$ is invertible at $(0,\xi)$. The formal implicit function theorem therefore gives a unique solution $z=Z_\xi(\tau)\in K'[[\tau]]^r$, with $Z_\xi(0)=\xi$. Setting $u_i = \tau^{\lambda_j} Z_{\xi,i}(\tau)$ for $i\in B_j$, the divided equations and \eqref{eq:graph} give $\Xi_1=\cdots=\Xi_{r-1}=0$, and $\Xi_r=\tau^\lambda$. Since $\Xi_r$ is nonzero, this substitution
annihilates the saturation defining $A_\cP$. It therefore induces a surjection
\[
\varphi_\xi:\tilde A\longrightarrow K'[[\tau]].
\]
Its kernel is a minimal prime of $\tilde A$, and distinct points $\xi$ give distinct kernels.

Conversely, suppose $A_\cP\ne0$ and let $\mathfrak p$ be a minimal prime of $\tilde A$. By \Cref{lem:dvr}, the one-dimensional domain $\tilde A/\mathfrak p$ embeds in a complete discrete valuation
ring $\cO$. In $\cO$ we have $t=\tau^\lambda\ne0$ and $v(u_i)>0$.
Applying \Cref{lem:weights} to each block gives
\[
\min_{i\in B_j}v(u_i) =\lambda_jv(\tau).
\]
Consequently, the divided coordinates $z_i=u_i/\tau^{\lambda_j}$ are integral. Reducing \eqref{eq:divided} shows that their reductions give a point $\xi\in Y_\cP(K')$, since this scheme splits over $K'$.

By the uniqueness in the formal implicit function theorem, we must have $z=Z_\xi(\tau)$ in $\cO$. Hence every $u_i$ has the image prescribed by $\varphi_\xi$. In fact, $\tilde A/\mathfrak p\cong K'[[\tau]]$, and $\mathfrak p=\ker\varphi_\xi$.

We have therefore obtained a bijection between the minimal primes of $\tilde A$ and the points of $Y_\cP(K')$, with each generic field factor equal to $K'((\tau))$. If $A_\cP\ne0$, taking dimensions over
$K'((\tau))$ gives
\[
m_\cP =\dim_{K'((\tau))} \, \tilde A[1/\tau] =\# Y_\cP(K') =\prod_{B\in\cP} \, \Psi(B).
\]
If $A_\cP=0$, the construction of $\varphi_\xi$ shows that $Y_\cP(K')$ must be empty, so both sides are zero.
\end{proof}

Geometrically, a branch of the retained germ is a family in which the block $B_j$ collapses at the speed $|\Xi_r|^{1/w_j}$, and after rescaling the block carries a one-zero differential with residues $\e_{B_j}$; the multiplicity counts these limits together with the $w_j$ choices of scale in each block. If all blocks are minimal adapted subsets, \Cref{prop:nonresonant} gives $m_\cP=\prod_B(M_B-1)!/(M_B-|B|)!$, the product of the degrees of the internal equations. For other blocks, the multiplicity is smaller and can vanish.

\begin{example}\label[example]{ex:four}
Let $B$ be a block of four simple poles with residues $(a,a,-a,-a)$, and let $p\ge5$. Its adapted partitions other than $\{B\}$ are two pairings, so $n(\e_B)=2-2=0$ by \eqref{eq:main}. This is clear directly: $T_1+T_2=T_3+T_4$ and $T_1^2+T_2^2=T_3^2+T_4^2$ imply $T_1T_2=T_3T_4$, so $\{T_1,T_2\}=\{T_3,T_4\}$, and no configuration is strict. If $\cP$ contains such a block, then $m_\cP=0$: the diagonal $\Delta_\cP$ lies in $X_\e$, but the flag never meets it as a component.
\end{example}

\section{Proof of Theorem B}\label{sec:proofs}

\begin{proof}[Proof of \Cref{thm:B}]
By \Cref{prop:removed} and~\eqref{eq:m-length}, the components discarded at step $r$ are the diagonals $\Delta_\cP$ with $\cP \in \Ad_{N-r}(\e)$ and $m_\cP \neq 0$, and $\Delta_\cP$ has multiplicity $m_\cP$. Different partitions have different diagonals, all of degree one, so by \eqref{eq:degree-cycle} and the discussion after \Cref{prop:flag}, $\beta_r$ is the sum of the $m_\cP$. \Cref{thm:local} evaluates $m_\cP$, and the formula for $n_\mm(\e)$ is \eqref{eq:flag-sum}.
\end{proof}

With $r=N-|\cP|$, we have $(M-2)!/(M-N+r)!=(M-2)_{|\cP|-2}$, so the formula in \Cref{thm:B} matches \Cref{cor:recursion} term by term. The same number has two interpretations: the degree discarded by the flag along $\Delta_\cP$ and the number of solutions over a general line of residues that degenerate to type $\cP$. As the solution to the recursion in \Cref{sec:line} is purely combinatorial, \Cref{thm:B} provides a second proof of \eqref{eq:mainM}; for simple poles, this last step appears in \cite[\S4]{Sugiyama2}.

\begin{remark}\label[remark]{rem:chen-prado}
The hypothesis $M \leq p$ was used only to invert integers less than $M$ and to make $\tau\mapsto\tau^\lambda$ separable, so the proofs of \Cref{thm:A,thm:B} apply over any algebraically closed field of characteristic zero. Over $\C$, Chen and Prado count labeled differentials on $\PP^1$ with one zero of order $a$, poles of orders $b_1, \dots, b_n$, and prescribed residues as
\[
\sum_{s\ge1}(-1)^{s-1}(a+1)^{s-2} \sum_{\{J_1, \dots, J_s\}} \, \prod_{i=1}^s \, f(b_{J_i}-1,|J_i|+1), \hspace{5pt}\text{\rm with } f(x,y)=\frac{x!}{(x-y+2)!},
\]
where the inner sum is over partitions of the poles into blocks with residue sum zero and $b_J = \sum_{i\in J} \, b_i$; see \cite[Thm.~1.2]{ChenPrado}. With $a=M-2$ and $f(M_J-1,|J|+1)=(M_J-1)!/(M_J-|J|)!$, this is \eqref{eq:mainM}. We are not aware of a reference for the higher-pole analog of the local multiplicity formula in \Cref{thm:B} over $\C$.
\end{remark}

\section{Examples}\label{sec:examples}

We illustrate the counting formula and the degree-flag method through several examples. The first two concern simple poles and show how resonance affects the count, including a phenomenon specific to characteristic $p$. The remaining examples involve higher-order poles and make the contributions of collision diagonals explicit.

\begin{example}\label[example]{ex:pairs}
Let $p>5$ and $\e=(a,-a,b,-b,c,-c)$, so $h=5$, with $a\ne\pm b$, $a\ne\pm c$, and $b\ne\pm c$. The adapted pairs are the three opposite pairs. An adapted triple cannot contain an opposite pair, so it contains one label from each pair and corresponds to a relation $\epsilon_1a+\epsilon_2b+\epsilon_3c=0$ with signs $\epsilon_i$; such a relation is unique up to a global sign, since two relations differing in one or two signs would force $2a$, $2b$, or $2c$ to vanish. An adapted set of four labels is the complement of an adapted pair. Thus, the adapted partitions are the one-block partition ($\mu=120$), the three partitions into an opposite pair and the remaining four labels ($\mu=6$ each), the partition into three opposite pairs ($\mu=1$), and, if some signed sum $\pm a\pm b\pm c$ vanishes, the partition into two triples ($\mu=4$). By \eqref{eq:main},
\[
n_5(\e)=24-18+5\cdot1=11\hspace{3pt}\text{or}\hspace{3pt} n_5(\e)=24-22+5\cdot1=7.
\]
The partition into three pairs gives a line in $ X_\e \subseteq \PP^4$. In the resonant case, the flag also discards the point of the two-triple partition with multiplicity $4$, and the count drops by $4$. For instance, $(a,b,c)=(1,2,4)$ is not resonant in this sense for $p \geq 11$, and $(1,2,3)$ is resonant for $p \geq 7$.
\end{example}

\begin{example}\label[example]{ex:vertical}
Let $p=7$ and $\e=(1,1,2,3,3,5,6)$, so $h=6$. The seven subsets
\[
\{1,2,3,4\},\ \{1,2,3,5\},\ \{1,4,5\},\ \{2,4,5\},\ \{1,2,6\},\ \{3,6\},\ \{1,7\}
\]
are adapted. Suppose a vector $x\in\C^7$ has zero sum on each. The third and fourth give $x_1=x_2$; the fifth and sixth yield $x_6=-2x_1$ and $x_3=2x_1$; the last yields $x_7=-x_1$; the first two give $x_4=x_5=-4x_1$; then the third yields $-7x_1=0$. So $x=0$, and $n_6(\e)$ cannot be obtained from a count in characteristic zero.

The adapted partitions with two blocks are the three partitions
\[
\{\{1,7\},\{2,3,4,5,6\}\},\quad\{\{2,7\},\{1,3,4,5,6\}\},\quad\{\{3,6\},\{1,2,4,5,7\}\}
\]
\sloppy with $\mu=24$, and the five partitions with a block $\{1,2,6\}$, $\{1,4,5\}$, $\{2,4,5\}$, $\{4,6,7\}$, or $\{5,6,7\}$ and its complement, with $\mu=12$. Those with three blocks are $\{\{1,7\},\{3,6\},\{2,4,5\}\}$ and $\{\{2,7\},\{3,6\},\{1,4,5\}\}$, with $\mu=2$. So $\Pe(t)=720t+132t^2+4t^3$ and
\[
n_6(\e)=120-132+6\cdot4=12 .
\]
The diagonals of the last two partitions are lines that meet at the point of $\{\{3,6\},\{1,2,4,5,7\}\}$.
\end{example}

\begin{example}\label[example]{ex:mixed}
Let $p=5$, $\mm=(2,1,1,1)$, and $\e=(1,-1,1,-1)$, so $M=5=p$. The adapted partitions other than $[4]$ are $\{\{1,2\},\{3,4\}\}$ and $\{\{1,4\},\{2,3\}\}$. In each, the block with the double pole has $\Upsilon=2$ and the other block has $\Upsilon=1$, so \eqref{eq:mainM} gives $n_\mm(\e)=3\cdot2-2\cdot2=2$. Explicitly, with poles $0,1,x,y$ and $\F_{25}=\F_5[u]/(u^2-2)$, the two strict configurations are $(x,y,c)=(1+u,2+3u,4+4u)$ and its conjugate. In \Cref{thm:B}, the forms $\Xi_1,\Xi_2$ on $\PP^2$ have degrees $2$ and $3$; nothing is discarded at the first step, and at the second step the points of the two bipartitions are discarded with multiplicity $(3-1)(2-1)=2$ each; so $\beta=(0,4)$ and $n_\mm(\e)=6-4=2$.
\end{example}

\begin{example}\label[example]{ex:mixed-excess}
Let $p=7$, $\mm=(2,1,1,1,1,1)$, and $\e=(1,-1,1,-1,1,-1)$, so $M=7=p$. No subset of odd size is adapted, so the adapted partitions with at least two blocks are the six partitions into three opposite pairs and the nine partitions into an opposite pair and four labels. In \Cref{thm:B}, the diagonals of the former are lines discarded at step $3$, each with multiplicity $(3-1)\cdot1\cdot1=2$, so $\beta_3=12$. A partition into a pair and four labels is discarded at step $4$ with multiplicity $8$ if the double pole lies in the block of four, since that block has count $2$ by \Cref{ex:mixed} (the computation holds for $p=7$ as well), and $(5-1)\cdot2=8$. If the double pole lies in the pair, the block of four consists of simple poles, its count is $0$ by \Cref{ex:four}, and the diagonal is invisible to the flag. So $\beta_4=6\cdot8=48$, and
\[
n_\mm(\e)=\frac{5!}{1!}-\frac{5!}{4!}\cdot12-\frac{5!}{5!}\cdot48=120-60-48=12 .
\]
\end{example}

\section{Resonance strata}\label{sec:strata}

\begin{proof}[Proof of \Cref{thm:C}]
Let $\cX \subseteq \cH_{\mm,\cS}$ be the scheme of the statement, the fiber of $\Res$ over the section $\e$. By \Cref{prop:etale}, it is \'{e}tale over $\cS$, and it is affine over $\cS$ and of finite type. We check the existence part of the valuative criterion of properness with discrete valuation rings; see~\cite[Ch.~II, Ex.~4.11]{Hartshorne}. Let $\cO$ be a discrete valuation ring with maximal ideal $\m$, fraction field $L$, residue field $\kappa$ and valuation $v$, let $\Spec\cO \to \cS$ be a morphism, and let $(T,c) \in \cX(L)$. Then $(M-1)! \neq 0$ in $\kappa$, and the residues $e_i$ lie in $\cO^\times$. Take an integral affine representative $(T',c')$. By \Cref{lem:cluster}, $c'\in \cO$. If some cluster had two elements, then $v(c')>0$ by \Cref{cor:estimate}, so every class sum $e_C=c'h_C$ would lie in $\m$, hence vanish identically by hypothesis; choosing $C$ with $h_C$ a unit would give $c'=0$, which is absurd. So all clusters are singletons, and $c'$ is a unit because $c'h_{\{i\}}=e_i$. As $T'_1$ and $T'_2$ have distinct reductions, the passage back to the normalization $T_1=0$, $T_2=1$ has unit slope and integral translation; so $T$ is integral with distinct reductions and $c\in\cO^\times$, that is, $(T,c)\in \cX(\cO)$. Therefore $\cX$ is proper with finite fibers, hence finite, over $\cS$; see \cite[Tag~02LS]{Stacks}. A finite \'{e}tale morphism is finite locally free, its degree is constant on the connected scheme $\cS$, and the fiber over $\bar\sigma$ has $n_\mm(\e_{\bar\sigma})$ points.
\end{proof}

For a residue vector over $k$, the vectors with the same resonance pattern form an open subset of a linear subspace of $k^N$, and the universal vector over this subset satisfies the hypothesis of \Cref{thm:C}. Thus, $n_\mm$ is constant on this irreducible stratum. The count changes as the pattern grows, as \Cref{ex:pairs} shows, so over the whole space of residue vectors, the strict configurations do not form a finite \'{e}tale family.

Let us now compare with the characteristic-zero case. Fix the pattern $\Pi$ of some $\e \in (k^\times)^N$ with sum zero, with $M\le p$. For $A \subseteq [N]$, let $\chi_A \in \Z^N$ be its incidence vector, let $\Gamma \subseteq \Z^N$ be the lattice spanned by the $\chi_A$ for $A\in\Pi$, and let $\Gamma^{\mathrm{sat}} = \Q \Gamma \cap \Z^N$. Set
\[
\cS_\Pi = \Spec\Z_{(p)} \Big[x_1,\dots,x_N, \ \prod_{\emptyset \neq A \notin \Pi} \, \Big(\sum_{i\in A} \, x_i\Big)^{-1}\Big]\Big/\big(\langle m,x \rangle : m \in \Gamma^{\mathrm{sat}}\big).
\]
As $\Gamma^{\mathrm{sat}}$ is a direct summand of $\Z^N$, $\cS_\Pi$ is an open subscheme of an affine space over $\Z_{(p)}$, possibly empty. The universal vector over it satisfies the hypothesis of \Cref{thm:C} and has pattern $\Pi$ at every point. Let $\Sigma_p \subseteq \F_p^N$ be the image of $\Gamma^{\mathrm{sat}}$.

\begin{proposition}\label[proposition]{prop:horizontal}
The special fiber of $\cS_\Pi$ is nonempty if and only if $\chi_A \bmod p\notin\Sigma_p$ for every nonempty $A \notin \Pi$. This holds when $\Gamma$ has the same rank over $\Q$ as its image in $\F_p^N$ over $\F_p$. When the special fiber is nonempty, $\Pi$ is the pattern of a complex residue vector, and $n_\mm(\e)$ equals the count for any such vector, so that~\eqref{eq:mainM} for $\e$ also follows from \cite[Thm.~1.2]{ChenPrado}.
\end{proposition}

\begin{proof}
The form $\sum_{i\in A} \, x_i$ vanishes on the annihilator of $\Sigma_p$ in $\bar\F_p^N$ if and only if $\chi_A\bmod p \in \Sigma_p$. A vector space over an infinite field is not a finite union of proper subspaces, which gives the first claim. If the two ranks agree, the index of $\Gamma$ in $\Gamma^{\mathrm{sat}}$ is prime to $p$, so $\Sigma_p$ is the image of $\Gamma$; then $\e$ annihilates $\Sigma_p$ while $\sum_{i\in A} \, e_i\ne0$ for $\emptyset \neq A \notin \Pi$, so $\chi_A \bmod p \notin \Sigma_p$. If the special fiber is nonempty, then $\cS_\Pi$ is a nonempty open subscheme of an affine space over $\Z_{(p)}$, hence integral, and its generic fiber is nonempty. By \Cref{thm:C}, the counts at geometric points of the two fibers agree. By constancy on strata, the first is $n_\mm(\e)$ and the second is the count for any complex vector with pattern $\Pi$.
\end{proof}

The criterion fails for \Cref{ex:vertical}: there $\Gamma$ has rank $7$, so $\Gamma^{\mathrm{sat}}=\Z^7$ and $\cS_\Pi$ is empty.

\section{Remarks}\label{sec:remarks}

We conclude this article with some connections to earlier work and
questions beyond the scope of this paper. We first relate our counting formula to the realization of vertices in Hurwitz trees and to existing criteria involving integer lifts of residue vectors. We then discuss the limitations of the first-band hypothesis and possible extensions of the method.

\emph{Hurwitz trees.} By \cite[Thm.~3.5, Prop.~3.18]{Henrio}, a strict configuration of simple poles with residues in $\F_p$ is precisely what is needed to realize a vertex of a Hurwitz tree of the type treated there. Thus, in the first band, \Cref{cor:simple} determines this vertex condition. We have not tried to turn it into a count of conjugacy classes of automorphisms, which would also require comparing different labelings and different lifts of the same configuration. To build covers with prescribed inertia, one still has to make the vertex data compatible along the tree and to pass from local to global, as discussed in \cite{HOPS,ObusSurvey}.

\emph{Integer lifts.} Let all poles be simple and $\e \in (\F_p^\times)^N$, let $A \in \Z^N$ be a lift of $\e$ with $\sum_i \, A_i=0$, and put $k_A = \gcd_i(A_i)$ and $n_A = \sum_i \, \max(A_i,0)$. Bouw, Wewers and Zapponi showed that $n_h(\e)>0$ implies $n_A \geq k_A \min(h,p)$ for every $A$ (cf. \cite[Cor.~4.2]{BWZ}), and that the existence of an $A$ with $k_A h \leq n_A < k_Ap$ implies $n_h(\e) > 0$ (cf. \cite[Thm.~4.5]{BWZ}). The second condition can hold only for patterns that occur in characteristic zero. Indeed, $k_A$ is prime to $p$, and the subset sums of $A/k_A$ have absolute value at most $n_A/k_A<p$, so they vanish as soon as they vanish modulo $p$; thus $A$ has the pattern of $\e$. In particular, it never holds for the vector of \Cref{ex:vertical}, for which \Cref{cor:simple} gives $n_6(\e)=12$.

\emph{Beyond the first band.} If $\e \in (\F_p^\times)^N$ and $h=qp+a$ with $q \geq 1$ and $1 \leq a<p$, the moments $F_{p\nu}=F_\nu^p$ are redundant, and $U_\e$, if nonempty, is smooth of dimension $q$ \cite[Prop.~3.16(c)]{Henrio}. The natural invariant is the degree of its closure. Our method does not extend directly because the integration in \Cref{lem:obstruction} is no longer possible. Finding the analog of \Cref{thm:A} in this range and a moduli-theoretic interpretation of the multiplicities $m_\cP$ in terms of the boundary of spaces of multi-scale differentials \cite{BCGGM1,BCGGM2} remain open problems.

\end{document}